\documentclass[11pt,a4paper]{amsart}
\usepackage{amssymb,amsmath,epsfig,graphics,mathrsfs,enumerate,verbatim}
\usepackage[pagebackref,colorlinks=true,linkcolor=blue,citecolor=blue]{hyperref}
\usepackage{fancyhdr}
\hypersetup{
 colorlinks   = true,
 urlcolor     = blue,
 linkcolor    = blue,
 citecolor   = blue,
 bookmarksopen=true
}

\usepackage{amsmath}
\usepackage{amsfonts}
\usepackage{amssymb}
\usepackage{amsthm}
\usepackage{epsfig,graphics,mathrsfs}
\usepackage{graphicx}
\usepackage{dsfont}

\usepackage[usenames, dvipsnames]{color}

\usepackage[a4paper,textwidth=16.1cm,textheight=23.3cm,
  hcentering,top=3.5cm,headheight=15pt,footskip=28pt]{geometry}
\def \N {\mathbb{N}}

\def \phi {\varphi}

\def \R {\mathbb{R}}

\newcommand{\Rn}{\mathbb R^n}

\newcommand{\eps}{\ve}

\newcommand{\p}{\partial}

\numberwithin{equation}{section}

\newcommand{\beq}{\begin{equation}}
\newcommand{\bea}[1]{\begin{array}{#1} }
\newcommand{\eeq}{ \end{equation}}
\newcommand{\ea}{ \end{array}}

\newcommand{\ve}{\varepsilon}

\newtheorem{theorem}{Theorem}[section]
\newtheorem{lemma}[theorem]{Lemma}
\newtheorem{proposition}[theorem]{Proposition}

\newtheorem{remark}[theorem]{Remark}
\newtheorem{definition}[theorem]{Definition}

\numberwithin{equation}{section}

\newtheorem{theoremA}{Theorem}

\newcommand{\DN}{\Delta^{N}_{p,\Phi}}
\newcommand{\Tr}{\operatorname{tr}}
\newcommand{\Mp}{\mathcal M^{+}}
\newcommand{\Mm}{\mathcal M^{-}}
\newcommand{\Sym}{\operatorname{Sym}(n)}
\newcommand{\Lin}{\mathcal L}

\hypersetup{colorlinks=true,linkcolor=blue,citecolor=blue,
  pdftitle={Hoelder continuity of the gradient for the parabolic normalized Finsler p-Laplacian},
pdfauthor={}}
\makeatletter
\@ifundefined{subjclassname@2020}{\@namedef{subjclassname@2020}{\textup{2020} Mathematics Subject Classification}}{}
\makeatother
\begin{document}
\newcommand{\hs}{\mathbb H}
\newcommand{\hsc}{\overline{\mathbb H}}
\newcommand{\fa}{\mathfrak a}
\newcommand{\bx}{\mathcal Q}
\newcommand{\Dh}{\mathcal D(\hs)}
\newcommand{\qs}{q_\star}
\newcommand{\ts}{2^\star}

\title[]
{H\"older continuity of the gradient for the parabolic normalized Finsler $p$-Laplacian}
\author{Nicola Garofalo}
\address[Nicola Garofalo]{School of Mathematical and Statistical Sciences\\
Arizona State University}
\email{nicola.garofalo@asu.edu}
\date{}

\begin{abstract}
Let $\Phi$ be a strongly convex Minkowski norm in $\Rn$ of class $C^{2,1}$ away from the origin, and
let $1<p<\infty$. We prove that viscosity solutions of the parabolic normalized Finsler
$p$-Laplace equation $u_t=\DN u$ have H\"older continuous spatial gradient, with estimates
which depend only on $n$, $p$ and $\Phi$. The result holds for the larger class of equations
$u_t=\Tr\big(A(Du)D^2u\big)$, in which the matrix $A(\xi)$ is uniformly elliptic,
homogeneous of degree zero, and Lipschitz continuous on the unit sphere. When $\Phi$ is the
Euclidean norm we recover the theorem of Jin and Silvestre.
\end{abstract}
\maketitle

\tableofcontents

\section{Introduction}

Let $n\ge2$. A \emph{Minkowski norm} in $\Rn$ is a convex function
$\Phi:\Rn\to[0,\infty)$ such that
\begin{equation}\label{minkowski}
 \Phi(\xi)>0\quad\text{for }\xi\ne0,\qquad\qquad
 \Phi(\tau\xi)=\tau\,\Phi(\xi)\quad\text{for every }\xi\in\Rn\text{ and }\tau>0 .
\end{equation}
Let $\Phi$ be a Minkowski norm in $\Rn$, and let $1<p<\infty$. The Euler--Lagrange equation of
the energy
\[
 \mathscr E_p(u)=\frac1p\int\Phi(Du)^p\,dx
\]
is governed by the Finsler $p$-Laplacian
\[
 \Delta_{p,\Phi}u=\operatorname{div}\big(\Phi(Du)^{p-1}\,\nabla\Phi(Du)\big).
\]
This operator is in divergence form and homogeneous of degree $p-1$, and when $\Phi$ is the
Euclidean norm it is the standard $p$-Laplacian. We are concerned with its normalized version
\begin{equation}\label{eq:normalized}
 \DN u=\Phi(Du)^{2-p}\,\Delta_{p,\Phi}u
 =\Phi(Du)^{2-p}\,\operatorname{div}\big(\Phi(Du)^{p-1}\,\nabla\Phi(Du)\big).
\end{equation}
The operator $\DN$ is homogeneous of degree one, but it is no longer in divergence form.
At the points where $Du\ne0$ one has
\begin{equation}\label{eq:trace}
 \DN u=\Tr\big(A_\Phi(Du)\,D^2u\big),
\end{equation}
where for $\xi\in\Rn\setminus\{0\}$
\begin{equation}\label{eq:APhi}
 A_\Phi(\xi)=\Phi(\xi)\,\nabla^2\Phi(\xi)+(p-1)\,\nabla\Phi(\xi)\otimes\nabla\Phi(\xi).
\end{equation}
When $\Phi$ is the Euclidean norm, \eqref{eq:normalized} is the normalized $p$-Laplacian
\[
 \Delta^N_pu=\Delta u+(p-2)\,\frac{\langle D^2u\,Du,Du\rangle}{|Du|^2} .
\]
The interest of the operator $\DN$ comes from several directions. By \eqref{eq:APhi} it can
be written as
\begin{equation}\label{interp}
 \DN u=\Phi(Du)\,\operatorname{div}\big(\nabla\Phi(Du)\big)
 +(p-1)\,\big\langle D^2u\,\nabla\Phi(Du),\nabla\Phi(Du)\big\rangle ,
\end{equation}
and therefore it interpolates between two operators of independent interest. The first term
in \eqref{interp} is the operator which appears in the level set formulation of the
anisotropic mean curvature flow, in which every level set of $u$ moves with a normal velocity
determined by its anisotropic mean curvature. Anisotropic surface energies, and the Wulff
shapes which minimize them, have their origin in the theory of crystals, see \cite{Ta}. The
motion by anisotropic mean curvature, for a smooth and strictly convex anisotropy, was
studied in the framework of Finsler geometry in \cite{BP}, where the corresponding level set
equation is derived. We refer to \cite{Gi} for the theory of viscosity solutions of such
equations. Anisotropic energies may exhibit phenomena which are absent in the isotropic case.
For instance, nonlinear entire minimal graphs for uniformly elliptic integrands exist already
over $\R^4$, whereas for the area functional they exist only over $\R^n$ with $n\ge8$, see
\cite{MY} and the references therein. The second differential term in \eqref{interp} is the Finsler
infinity Laplacian, which arises in $L^\infty$-variational problems associated with the norm
$\Phi$, see \cite{ACJS}, and in tug-of-war games, see also \cite{Mo}. When $\Phi$ is the Euclidean norm, the parabolic
equation associated with \eqref{eq:normalized} describes the value functions of tug-of-war
games with noise \cite{MPR}. In this case the interpolation \eqref{interp} between the mean
curvature flow and the normalized infinity Laplacian, and its significance in image
processing, are discussed in \cite{Do}. Since the operator is homogeneous of degree one, the
evolution does not depend on the brightness of the initial image. The mean curvature term
preserves and sharpens edges, while the infinity Laplacian term diffuses in the direction of
the gradient, and is used in the reconstruction of damaged images. An anisotropic norm is natural in all these contexts, since
it encodes a preferred set of directions in the medium, or in the rules of the game.

In this paper we study the regularity of viscosity solutions of the evolution equation
\begin{equation}\label{eq:flow}
 u_t=\DN u .
\end{equation}
We assume that $\Phi$ satisfies
\begin{equation}\label{hyp}
 \Phi\in C^{2,1}_{\rm loc}(\Rn\setminus\{0\}),\qquad\qquad
 \nabla^2\Big(\frac12\,\Phi^2\Big)(\xi)\ge\lambda_0\,I\quad\text{for every }\xi\ne0,
\end{equation}
for some $\lambda_0>0$. The second condition in \eqref{hyp} expresses the uniform convexity
of the unit ball $\{\Phi\le1\}$. By the homogeneity in \eqref{minkowski}, the function
$\nabla^2(\frac12\Phi^2)$ is homogeneous of degree zero, so that \eqref{hyp} needs to be
verified only on the unit sphere.

In the Euclidean case the equation \eqref{eq:flow} is a special instance of a general class
of quasilinear parabolic equations, whose coefficients depend on the gradient through
$|Du|^2$, which was considered in the notes \cite{Ga}. There it was observed that, unlike the
parabolic $p$-Laplace equation, the normalized equation is uniformly parabolic in its
dependence on the Hessian, see also \cite{JS}. The equation was subsequently studied in
\cite{Do} and \cite{BG}. The
H\"older continuity of the gradient of viscosity solutions was proved by Jin and Silvestre in
\cite{JS}. Their result was extended to a class of singular and degenerate equations in
\cite{IJS}. For the stationary normalized $p$-Poisson equation the corresponding result is
proved in \cite{APR}.

The equation \eqref{eq:flow} is uniformly parabolic, but its coefficients are discontinuous
at the points where the gradient vanishes. For this reason the general $C^{1,\alpha}$ theory
for viscosity solutions of uniformly parabolic equations \cite{Wa1,Wa2} does not apply
directly. When $\Phi$ is close to the Euclidean norm and $p$ is close to $2$, the
$C^{1,\alpha}$ regularity follows from the results in \cite{LY}, which concern functions in
solution classes with close ellipticity constants. To the best of our knowledge, for a
general norm $\Phi$ the H\"older continuity of the gradient of solutions of \eqref{eq:flow}
has not been established. Our main result fills this gap.

We denote by $B_r(x_0)$ the Euclidean ball of radius $r$ centered at $x_0$, and by
\[
 Q_r(x_0,t_0)=B_r(x_0)\times(t_0-r^2,t_0]
\]
the backward parabolic cylinder. We write $B_r=B_r(0)$ and $Q_r=Q_r(0,0)$.

\begin{theoremA}\label{thm:finsler}
Let $\Phi$ be a Minkowski norm in $\Rn$ which satisfies \eqref{hyp}, and let $1<p<\infty$.
There exist
constants $\alpha\in(0,1)$ and $C>0$, depending only on $n$, $p$, $\lambda_0$ and the
$C^{2,1}$ norm of $\Phi$ on the unit sphere, with the following property. Let
$u\in C(\overline{Q_1})$ be a viscosity solution of \eqref{eq:flow} in $Q_1$. Then $u$ is
differentiable with respect to $x$ at every point of $Q_{1/2}$, and for all
$(x,t),(y,s)\in Q_{1/2}$
\begin{equation}\label{mainest}
 |Du(x,t)|\le C\,\|u\|_{L^\infty(Q_1)},\qquad
 |Du(x,t)-Du(y,s)|\le C\,\|u\|_{L^\infty(Q_1)}\,\Big(|x-y|+|t-s|^{\frac12}\Big)^{\alpha}.
\end{equation}
Moreover,
\begin{equation}\label{timeest}
 |u(x,t)-u(x,s)|\le C\,\|u\|_{L^\infty(Q_1)}\,|t-s|^{\frac{1+\alpha}{2}} .
\end{equation}
\end{theoremA}

Our proof of Theorem \ref{thm:finsler} uses only three properties of the matrix $A_\Phi$ in \eqref{eq:APhi}: it is homogeneous of degree
zero, it is uniformly elliptic, and it is Lipschitz continuous on the unit sphere. For this
reason we find it convenient to prove the result for a general class of equations. Let
\[
 A:\Rn\setminus\{0\}\longrightarrow\Sym
\]
be a function with values in the space $\Sym$ of symmetric $n\times n$ matrices, and suppose
that there are constants $0<\lambda\le\Lambda$ and $L_A>0$ such that
\begin{gather}
 A(\tau\xi)=A(\xi)\qquad\text{for every }\xi\ne0\text{ and }\tau>0,\label{A1}\\
 \lambda\,I\le A(\xi)\le\Lambda\,I\qquad\text{for every }\xi\ne0,\label{A2}\\
 |A(\xi)-A(\eta)|\le L_A\,|\xi-\eta|\qquad\text{for every }\xi,\eta\text{ with }
 |\xi|=|\eta|=1.\label{A3}
\end{gather}
Here $|M|$ denotes the operator norm of a matrix $M$. We consider the equation
\begin{equation}\label{eq:A}
 u_t=\Tr\big(A(Du)\,D^2u\big).
\end{equation}

\begin{theoremA}\label{thm:general}
Let $A$ satisfy \eqref{A1}, \eqref{A2} and \eqref{A3}. There exist constants
$\alpha\in(0,1)$ and $C>0$, depending only on $n$, $\lambda$, $\Lambda$ and $L_A$, such that
every viscosity solution $u\in C(\overline{Q_1})$ of \eqref{eq:A} in $Q_1$ satisfies the
conclusions of Theorem \ref{thm:finsler}.
\end{theoremA}

Theorem \ref{thm:finsler} follows from Theorem \ref{thm:general}, since by Lemma
\ref{lem:APhi} below the matrix $A_\Phi$ satisfies \eqref{A1}, \eqref{A2} and \eqref{A3}. If
$c\in\R$, then $u$ solves $u_t-\DN u=c$ if and only if $u-ct$ solves \eqref{eq:flow}. Hence
Theorem \ref{thm:finsler} applies also to equations with a constant right-hand side.

We next comment on the regularity assumption in \eqref{hyp}.

\begin{remark}\label{rem:C2}
The assumption $\Phi\in C^{2,1}_{\rm loc}(\Rn\setminus\{0\})$ is used in the proof only through
the Lipschitz condition \eqref{A3}, and this condition enters in two places: the Lipschitz
estimate in Lemma \ref{lem:lip}, and the subsolution property in Lemma \ref{lem:sub}. In both
cases what is needed is the bound
\[
 \big|D_\xi A(\xi)\big|\le\frac{L_A}{|\xi|},\qquad\xi\ne0,
\]
for the derivative of the coefficients. In the remaining steps of the proof it suffices that
$A$ be continuous on the unit sphere, and the constants then depend also on its modulus of
continuity. It is natural to ask whether Theorem
\ref{thm:finsler} continues to hold when $\Phi$ is only of class $C^2$ away from the origin.

When $p=2$ the answer is affirmative. In this case $A_\Phi=\nabla^2(\frac12\Phi^2)$, and the
equation \eqref{eq:flow} is in divergence form,
\[
 u_t=\operatorname{div}\Big(\nabla\Big(\frac12\,\Phi^2\Big)(Du)\Big).
\]
More precisely, the conclusion of Theorem \ref{thm:finsler} holds for viscosity solutions
whenever $\Phi\in C^2(\Rn\setminus\{0\})$ satisfies the second condition in \eqref{hyp}, with
constants which depend only on $n$, $\lambda_0$ and the constant $\Lambda_0$ in
\eqref{hessup}. To see this, we let $G=\frac12\Phi^2$, we fix a standard mollifier
$\eta_\eps$, and we consider the vector field
\[
 a_\eps=\nabla G*\eta_\eps .
\]
Its differential $Da_\eps=(\nabla^2G)*\eta_\eps$ is smooth and symmetric, and
$\lambda_0I\le Da_\eps\le\Lambda_0I$. Moreover, $Da_\eps(\xi)$ belongs to the closed convex
hull of the set $\{\nabla^2G(e)\mid|e|=1\}$, and $Da_\eps\to\nabla^2G$ locally uniformly in
$\Rn\setminus\{0\}$. Let $u^\eps$ be the smooth solution of the problem
\[
 u^\eps_t=\operatorname{div}\big(a_\eps(Du^\eps)\big)=\Tr\big(Da_\eps(Du^\eps)\,D^2u^\eps\big)
 \quad\text{in }Q_1,\qquad u^\eps=u\quad\text{on }\p_pQ_1,
\]
which is obtained as in the proof of Lemma \ref{lem:dirichlet}. The proofs of Lemmas
\ref{lem:conv} and \ref{lem:unique} show that $u^\eps\to u$ uniformly in $\overline{Q_1}$.
Every derivative $\p_ku^\eps$ solves the linear equation
\[
 \p_t\big(\p_ku^\eps\big)=\operatorname{div}\big(Da_\eps(Du^\eps)\,\nabla\p_ku^\eps\big),
\]
whose coefficients are measurable and lie between $\lambda_0I$ and $\Lambda_0I$. The De
Giorgi--Nash--Moser theory, see \cite{LSU} and \cite{Li}, combined with the Caccioppoli
inequality for $u^\eps$, bounds the H\"older norm of $Du^\eps$ in $Q_{1/2}$ independently of
$\eps$. The Caccioppoli inequality is obtained by testing the equation with $u^\eps\zeta^2$,
where $\zeta$ is a cut-off function, and by using the inequality
\[
 \big\langle a_\eps(\xi)-a_\eps(0),\xi\big\rangle\ge\lambda_0\,|\xi|^2 .
\]
Letting $\eps\to0$ we obtain \eqref{mainest}. The estimate \eqref{timeest} follows from Lemma
\ref{lem:time}, applied in small cylinders to the difference between $u^\eps$ and a linear
function. We note that in this argument no equivalence between weak and viscosity solutions is
needed.

When $p\ne2$ the question is open. The equation \eqref{eq:flow} can be written as
\[
 \Phi(Du)^{p-2}\,u_t=\operatorname{div}\big(\Phi(Du)^{p-1}\,\nabla\Phi(Du)\big),
\]
and this form can be differentiated when $\Phi$ is only of class $C^2$. The subsolution in
Lemma \ref{lem:sub} then becomes a subsolution of an equation of the type
\[
 \omega\,V_t=\operatorname{div}\big(\omega\,A_\Phi(Du)\,\nabla V\big),\qquad\text{with}\quad
 \omega=\Phi(Du)^{p-2},
\]
up to a first-order term which contains no derivatives of $A_\Phi$.

In the region where this subsolution is relevant, $|Du|$ is bounded away from zero, and the
weight $\omega$ is bounded above and below by positive constants. The difficulty is therefore
not a degeneracy of the weight, but its dependence on $t$. When the weight depends only on
$x$, a Harnack inequality holds even for degenerate weights of class $A_2$, see \cite{CS}.
When the weight depends also on $t$, and no control on its time derivative is available, we
do not know a weak Harnack inequality for equations of this type. If one divides the equation by $\omega$, one obtains a first-order
term whose coefficient has the size of $|D^2u|/|Du|$, exactly as in the nondivergence
formulation. The assumption \eqref{A3} is what allows us to control such a term. For elliptic
equations which hold where the gradient is large, a Harnack inequality with an unbounded drift
was proved in \cite{Moo} under the assumption that the drift belongs to $L^n$. No integrability
of this kind is known a priori for the quantity $|D^2u|/|Du|$, and a parabolic counterpart of
the result in \cite{Moo} would also be needed.
\end{remark}

The proof of Theorem \ref{thm:general} adapts the elegant strategy introduced by Jin and
Silvestre in \cite{JS} for the normalized $p$-Laplacian, and the architecture of the argument
is theirs. Its central idea is an alternative between the decay of the gradient in a smaller
cylinder and the closeness of the solution to a linear function, which rests on the
subsolution property in Lemma \ref{lem:sub}, followed by an improvement of flatness in the
second case. Our contribution is to show that each step of their argument can be carried
out using only the structure conditions \eqref{A1}, \eqref{A2} and \eqref{A3}. We now
describe the main steps, and the points where these conditions enter.

The first step is a regularization. We replace $A$ by smooth matrices $A_\eps$, which
coincide with $A$ when $|\xi|\ge2\eps$, and which are constant near the origin. The solutions
$u^\eps$ of the regularized problems are smooth, and they converge to $u$ as $\eps\to0$. All
the estimates are proved for $u^\eps$, uniformly in $\eps$.

The second step is a Lipschitz estimate. It is obtained with Bernstein's method. If $v$ is a
smooth solution and $\Lin$ denotes the linearized operator, then
\begin{equation}\label{bochner}
 \Lin\big(\Psi(Dv)\big)=\Tr\big(A_\eps(Dv)\,D^2v\,\nabla^2\Psi(Dv)\,D^2v\big)
\end{equation}
for every smooth function $\Psi$. With $\Psi(\xi)=\frac12|\xi|^2$ the right-hand side is
bounded from below by $\lambda\,|D^2v|^2$. Since $\Lin(\langle Dv,e\rangle)=0$ for every
vector $e$, the identity \eqref{bochner} is also the source of the subsolution property
described above. The drift of the operator $\Lin$ contains the derivatives of $A$, and by
\eqref{A1} and \eqref{A3} it is bounded by a multiple of $|D^2v|/|Dv|$. In the region where
$|Dv|$ is bounded from below the drift can therefore be absorbed by the positive term in
\eqref{bochner}.

The third step is an alternative. Suppose that $|Dv|\le1$ in $Q_1$. Either for every unit
vector $e$ the set where $\langle Dv,e\rangle\le \ell$ occupies a fixed fraction of $Q_1$, and
then $|Dv|\le1-\delta$ in a smaller cylinder; or there is a unit vector $e$ such that
$\langle Dv,e\rangle>\ell$ in most of $Q_1$, and then $v$ is close to a linear function with
slope $e$. In the first case we rescale and repeat the argument. In the second case the
gradient of $v$ stays close to a vector of length one, where the equation is a small
perturbation of an equation with constant coefficients. An improvement of flatness argument
then gives a $C^{1,\alpha}$ estimate.

Within this strategy, the anisotropic structure requires arguments which differ from those
available in the isotropic case. When $\Phi$ is the Euclidean norm, the equation is invariant under
rotations, and the direction of the gradient is an eigenvector of the coefficient matrix.
For a general Minkowski norm neither property holds. Indeed, by \eqref{eq:APhi} and
\eqref{euler},
\[
 A_\Phi(\xi)\,\xi=(p-1)\,\Phi(\xi)\,\nabla\Phi(\xi),
\]
and the vector $\nabla\Phi(\xi)$ is in general not parallel to $\xi$. For this reason all
the estimates in the paper are derived from the structure conditions \eqref{A1},
\eqref{A2} and \eqref{A3} alone. The regularization $A_\eps$ is not modeled on an explicit
form of the coefficients, and the first-order terms of the linearized operator are
controlled only through \eqref{A1} and \eqref{A3}. Moreover, since $A_\Phi$ is only
Lipschitz continuous on the unit sphere, the last step of the proof requires an
approximation of $A$ by averages over rotations, combined with a stability argument for
viscosity solutions at the points where the gradient of the test function vanishes.

The paper is organized as follows. In Section \ref{sec:prel} we fix the notation, we verify
the structure conditions for the normalized Finsler $p$-Laplacian, and we recall the results
from the theory of uniformly parabolic equations that we use. Section \ref{sec:approx} is
devoted to the regularization, to the Lipschitz estimate, and to a H\"older estimate in time.
In Section \ref{sec:alt} we prove the two alternatives. Section \ref{sec:flat} deals with
solutions which are close to a linear function. The proofs of the main results are completed
in Section \ref{sec:proof}.

\section{Preliminaries}\label{sec:prel}

In this section we collect the material that is used in the rest of the paper. We begin by
recalling the properties of Minkowski norms, and we verify that the matrix $A_\Phi$ of the
normalized Finsler $p$-Laplacian satisfies the structure conditions \eqref{A1}, \eqref{A2} and
\eqref{A3}. We then recall the notion of viscosity solution, and the results from the
Krylov--Safonov theory that will be needed. In the last two subsections we introduce the
regularized matrices $A_\eps$, and we establish the basic identities for the linearized
operator.

\subsection{Minkowski norms}\label{SS:norms}

The properties of Minkowski norms that we recall in this subsection are well known, see for
instance \cite{BP, BFK, FK, CSa}. We recall that a Minkowski norm in $\Rn$ is a convex function $\Phi:\Rn\to[0,\infty)$ which
satisfies \eqref{minkowski}. A convex function which is finite in $\Rn$ is continuous. Since
$\Phi$ is positive on the unit sphere, and positively homogeneous of degree one, there exist
constants $\Lambda_\Phi\ge\lambda_\Phi>0$ such that for every $\xi\in\Rn$
\begin{equation}\label{equinorm}
 \lambda_\Phi\,|\xi|\le\Phi(\xi)\le\Lambda_\Phi\,|\xi| .
\end{equation}
From now on we assume that $\Phi$ is of class $C^2$ in $\Rn\setminus\{0\}$. If we
differentiate the identity $\Phi(\tau\xi)=\tau\,\Phi(\xi)$ with respect to $\xi$, we find that
for every $\xi\ne0$ and every $\tau>0$
\begin{equation}\label{homder}
 \nabla\Phi(\tau\xi)=\nabla\Phi(\xi),\qquad\qquad
 \nabla^2\Phi(\tau\xi)=\frac1\tau\,\nabla^2\Phi(\xi).
\end{equation}
Thus $\nabla\Phi$ is positively homogeneous of degree zero, and $\nabla^2\Phi$ is positively
homogeneous of degree $-1$. If instead we differentiate the identities
$\Phi(\tau\xi)=\tau\,\Phi(\xi)$ and $\nabla\Phi(\tau\xi)=\nabla\Phi(\xi)$ with respect to $\tau$,
and we set $\tau=1$, we obtain Euler's formulas
\begin{equation}\label{euler}
 \langle\nabla\Phi(\xi),\xi\rangle=\Phi(\xi),\qquad\qquad\nabla^2\Phi(\xi)\,\xi=0,
 \qquad\qquad\xi\ne0 .
\end{equation}
Since $\Phi$ is convex, the matrix $\nabla^2\Phi(\xi)$ is positive semidefinite. The second
identity in \eqref{euler} shows that it always has a nontrivial kernel, which contains the
vector $\xi$.

A central role is played by the function $\frac12\Phi^2$, and by its gradient
\begin{equation}\label{VPhi}
 V_\Phi(\xi):=\nabla\Big(\frac12\,\Phi^2\Big)(\xi)=\Phi(\xi)\,\nabla\Phi(\xi)\quad(\xi\ne0),
 \qquad\qquad V_\Phi(0)=0 .
\end{equation}
By \eqref{homder} the vector field $V_\Phi$ is positively homogeneous of degree one, and
\eqref{euler} gives
\[
 \langle V_\Phi(\xi),\xi\rangle=\Phi(\xi)^2,\qquad\xi\in\Rn .
\]
The Hessian matrix of $\frac12\Phi^2$ is
\begin{equation}\label{hessPhi}
 \nabla^2\Big(\frac12\,\Phi^2\Big)(\xi)=\Phi(\xi)\,\nabla^2\Phi(\xi)
 +\nabla\Phi(\xi)\otimes\nabla\Phi(\xi),\qquad\xi\ne0 .
\end{equation}
It is positive semidefinite, its entries are continuous in $\Rn\setminus\{0\}$, and by
\eqref{homder} they are positively homogeneous of degree zero. By the compactness of the unit
sphere there exists a constant $\Lambda_0>0$ such that
\begin{equation}\label{hessup}
 \Big\langle\nabla^2\Big(\frac12\,\Phi^2\Big)(\xi)\,v,v\Big\rangle\le\Lambda_0\,|v|^2,
 \qquad\xi\ne0,\ v\in\Rn .
\end{equation}

The convexity of $\Phi$, and even the strict convexity of $\Phi^2$, do not prevent the matrix
\eqref{hessPhi} from degenerating in some directions. For instance, for the norm
$(\xi_1^4+\xi_2^4)^{1/4}$ in $\R^2$ the Hessian of $\frac12\Phi^2$ is singular at the points
of the coordinate axes. The second condition in \eqref{hyp} excludes this possibility. It
requires that
\begin{equation}\label{PD}
 \Big\langle\nabla^2\Big(\frac12\,\Phi^2\Big)(\xi)\,v,v\Big\rangle\ge\lambda_0\,|v|^2,
 \qquad\xi\ne0,\ v\in\Rn .
\end{equation}
Because of the homogeneity, it suffices that the matrix \eqref{hessPhi} be positive definite
at every point of the unit sphere. We will use \eqref{PD} in the following form.

\begin{lemma}\label{lem:transv}
Let $\Phi$ be a Minkowski norm of class $C^2$ in $\Rn\setminus\{0\}$ which satisfies
\eqref{PD}. Let $\xi\ne0$, and let $v\in\Rn$ be such that $\langle\nabla\Phi(\xi),v\rangle=0$.
Then
\begin{equation}\label{transv}
 \big\langle\nabla^2\Phi(\xi)\,v,v\big\rangle\ge\frac{\lambda_0}{\Phi(\xi)}\,|v|^2 .
\end{equation}
In particular, the kernel of $\nabla^2\Phi(\xi)$ is spanned by $\xi$.
\end{lemma}

\begin{proof}
If $\langle\nabla\Phi(\xi),v\rangle=0$, then \eqref{hessPhi} and \eqref{PD} give
\[
 \Phi(\xi)\,\big\langle\nabla^2\Phi(\xi)\,v,v\big\rangle
 =\Big\langle\nabla^2\Big(\frac12\,\Phi^2\Big)(\xi)\,v,v\Big\rangle\ge\lambda_0\,|v|^2,
\]
which is \eqref{transv}. By the first identity in \eqref{euler} we have
$\langle\nabla\Phi(\xi),\xi\rangle>0$. Hence every vector of $\Rn$ is the sum of a multiple of
$\xi$ and of a vector $v$ with $\langle\nabla\Phi(\xi),v\rangle=0$, and the last assertion
follows from \eqref{transv} and from the second identity in \eqref{euler}.

\end{proof}

\subsection{The normalized Finsler $p$-Laplacian}

We now turn to the operator \eqref{eq:normalized}. We first justify the formula
\eqref{eq:trace}. If $u$ is a function of class $C^2$, at the points where $Du\ne0$ we have
\begin{align*}
 \operatorname{div}\big(\Phi(Du)^{p-1}\,\nabla\Phi(Du)\big)
 ={}&\Phi(Du)^{p-1}\sum_{i,j=1}^n\Phi_{\xi_i\xi_j}(Du)\,u_{ij}\\
 &+(p-1)\,\Phi(Du)^{p-2}\sum_{i,j=1}^n\Phi_{\xi_i}(Du)\,\Phi_{\xi_j}(Du)\,u_{ij}.
\end{align*}
Multiplying by $\Phi(Du)^{2-p}$ we obtain \eqref{eq:trace}, with the matrix $A_\Phi$ given by
\eqref{eq:APhi}. By \eqref{hessPhi} we can also write
\begin{equation}\label{APhi2}
 A_\Phi(\xi)=\nabla^2\Big(\frac12\,\Phi^2\Big)(\xi)
 +(p-2)\,\nabla\Phi(\xi)\otimes\nabla\Phi(\xi).
\end{equation}
In particular, when $p=2$ the operator $\DN$ is the Finsler Laplacian
$\operatorname{div}(V_\Phi(Du))$. The next lemma shows that the equation \eqref{eq:flow} belongs
to the class considered in Theorem \ref{thm:general}.

\begin{lemma}\label{lem:APhi}
Let $\Phi$ be a Minkowski norm in $\Rn$ which satisfies \eqref{hyp}, let $1<p<\infty$, and
let $A_\Phi$ be defined by \eqref{eq:APhi}. Then $A_\Phi$ satisfies \eqref{A1}, \eqref{A2} and
\eqref{A3}, with constants $\lambda$, $\Lambda$ and $L_A$ which depend only on $p$,
$\lambda_0$ and the $C^{2,1}$ norm of $\Phi$ on the unit sphere.
\end{lemma}

\begin{proof}
By \eqref{homder} we have $A_\Phi(\tau\xi)=A_\Phi(\xi)$ for every $\xi\ne0$ and $\tau>0$,
which is \eqref{A1}. The matrix $A_\Phi$ is a combination of $\Phi$, $\nabla\Phi$ and
$\nabla^2\Phi$. By \eqref{hyp} these functions are Lipschitz continuous on the unit sphere,
and this gives \eqref{A3}.

We now prove \eqref{A2}. Fix $\xi\ne0$ and $v\in\Rn$, let
\[
 c=\frac{\langle\nabla\Phi(\xi),v\rangle}{\Phi(\xi)},
\]
and set $v'=v-c\,\xi$. By the first identity in \eqref{euler} we have
\[
 \langle\nabla\Phi(\xi),v'\rangle=\langle\nabla\Phi(\xi),v\rangle-c\,\Phi(\xi)=0 .
\]
Using the second identity in \eqref{euler} and Lemma \ref{lem:transv}, we find
\[
 \Phi(\xi)\,\big\langle\nabla^2\Phi(\xi)\,v,v\big\rangle
 =\Phi(\xi)\,\big\langle\nabla^2\Phi(\xi)\,v',v'\big\rangle\ge\lambda_0\,|v'|^2,
\]
and therefore
\[
 \big\langle A_\Phi(\xi)\,v,v\big\rangle\ge\lambda_0\,|v'|^2+(p-1)\,c^2\,\Phi(\xi)^2 .
\]
To bound the right-hand side from below by a multiple of $|v|^2$, we observe that by
\eqref{hessPhi} and \eqref{euler}
\[
 \Big\langle\nabla^2\Big(\frac12\,\Phi^2\Big)(\xi)\,\xi,\xi\Big\rangle=\Phi(\xi)^2,
\]
and therefore \eqref{PD} gives $\Phi(\xi)^2\ge\lambda_0\,|\xi|^2$. Since $v=v'+c\,\xi$, we
obtain
\[
 |v|^2\le2\,|v'|^2+2\,c^2\,|\xi|^2\le2\,|v'|^2+\frac{2}{\lambda_0}\,c^2\,\Phi(\xi)^2 ,
\]
and hence
\[
 \big\langle A_\Phi(\xi)\,v,v\big\rangle\ge\frac{\lambda_0}{2}\,\min\{1,p-1\}\,|v|^2 .
\]
On the other hand, by \eqref{APhi2} and \eqref{hessup},
\[
 \big\langle A_\Phi(\xi)\,v,v\big\rangle\le\Big(\Lambda_0+\max\{p-2,0\}\,
 \max_{|\eta|=1}|\nabla\Phi(\eta)|^2\Big)\,|v|^2 .
\]
This proves \eqref{A2}, with constants which depend only on $p$, $\lambda_0$ and the $C^2$
norm of $\Phi$ on the unit sphere.

\end{proof}

\subsection{Viscosity solutions}

We write the equation \eqref{eq:A} in the form $u_t=F(Du,D^2u)$, where
\[
 F(\xi,X)=\Tr\big(A(\xi)\,X\big),\qquad\xi\in\Rn\setminus\{0\},\quad X\in\Sym .
\]
The variable $X$ is a symmetric matrix, which plays the role of the Hessian of the unknown
function. The function $\xi\mapsto A(\xi)$ has no limit as $\xi\to0$. At the points where the
gradient of a test function vanishes the equation \eqref{eq:A} is therefore relaxed, by
means of the upper and lower semicontinuous envelopes of $F$. By \eqref{A1}, and by the
continuity of $A$ on the unit sphere, these envelopes at a point $(0,X)$ are
\[
 \max_{|e|=1}\Tr\big(A(e)\,X\big)\qquad\text{and}\qquad\min_{|e|=1}\Tr\big(A(e)\,X\big).
\]

We use the standard notion of viscosity solution, see \cite{CIL} and \cite{Gi}.

\begin{definition}\label{def:visc}
Let $U\subset\R^{n+1}$ be an open set. A function $u\in C(U)$ is a \emph{viscosity
subsolution} of \eqref{eq:A} in $U$ if the following holds. Let $(x_0,t_0)\in U$, and let
$\psi$ be a function which, in a neighborhood of $(x_0,t_0)$, has continuous derivatives
$\psi_t$, $D\psi$ and $D^2\psi$, and is such that $u-\psi$ has a local maximum at
$(x_0,t_0)$. Then at the point $(x_0,t_0)$
\[
 \psi_t\le\Tr\big(A(D\psi)\,D^2\psi\big)\quad\text{if }D\psi\ne0,\qquad\qquad
 \psi_t\le\max_{|e|=1}\Tr\big(A(e)\,D^2\psi\big)\quad\text{if }D\psi=0 .
\]
A \emph{viscosity supersolution} is defined in the same way, with a local minimum, reversed
inequalities, and the minimum in place of the maximum. A \emph{viscosity solution} is a
function which is both a viscosity subsolution and a viscosity supersolution.
\end{definition}

We will also use Definition \ref{def:visc} when $U$ is a cylinder $Q_r(y,s)$, which is not an
open set. In this case the points of the top $B_r(y)\times\{s\}$ belong to $U$, and the local
maxima and minima are understood relative to $Q_r(y,s)$.

The function $F$ is continuous on $(\Rn\setminus\{0\})\times\Sym$, it is
degenerate elliptic, and its envelopes at $(\xi,X)=(0,0)$ are both equal to zero. Under
these conditions the comparison principle of Giga, Goto, Ishii and Sato \cite{GGIS} applies,
see also \cite{Gi}. In particular we have the following uniqueness result. We denote by
\[
 \p_pQ_1=\big(\p B_1\times[-1,0]\big)\cup\big(\overline{B_1}\times\{-1\}\big)
\]
the parabolic boundary of $Q_1$.

\begin{lemma}\label{lem:unique}
Let $u_1,u_2\in C(\overline{Q_1})$ be viscosity solutions of \eqref{eq:A} in $Q_1$ such that
$u_1=u_2$ on $\p_pQ_1$. Then $u_1=u_2$ in $\overline{Q_1}$.
\end{lemma}

\subsection{Pucci operators and the Krylov--Safonov theory}

For $X\in\Sym$ with eigenvalues $e_1,\dots,e_n$ we consider the Pucci extremal operators
\[
 \Mp(X)=\Lambda\sum_{e_i>0}e_i+\lambda\sum_{e_i<0}e_i,\qquad\qquad
 \Mm(X)=\lambda\sum_{e_i>0}e_i+\Lambda\sum_{e_i<0}e_i.
\]
For every matrix $M$ such that
$\lambda I\le M\le\Lambda I$ one has
\begin{equation}\label{pucci}
 \Mm(X)\le\Tr(MX)\le\Mp(X),
\end{equation}
and $\Mp(-X)=-\Mm(X)$. In particular, if $v$ is a smooth function which satisfies
$v_t=\Tr(M(x,t)\,D^2v)$ for some measurable matrix $M$ with $\lambda I\le M\le\Lambda I$, then
\begin{equation}\label{pucciv}
 \Mm(D^2v)\le v_t\le\Mp(D^2v).
\end{equation}
We will use two results of the Krylov--Safonov theory for such inequalities. They hold for
viscosity solutions, and they are proved in \cite{Wa1}. A detailed exposition can be found in
\cite{IS}. The constants in the next two lemmas depend only on $n$, $\lambda$ and $\Lambda$.

\begin{lemma}[H\"older estimate]\label{lem:KS}
There exist $\beta\in(0,1)$ and $C>0$ such that, if $w\in C(\overline{Q_1})$ satisfies
$\Mm(D^2w)\le w_t\le\Mp(D^2w)$ in $Q_1$ in the viscosity sense, then for all
$(x,t),(y,s)\in Q_{1/2}$
\[
 |w(x,t)-w(y,s)|\le C\,\|w\|_{L^\infty(Q_1)}\,\Big(|x-y|+|t-s|^{\frac12}\Big)^{\beta} .
\]
\end{lemma}

\begin{lemma}[From a lower bound in measure to a uniform lower bound]\label{lem:measure}
For every $\mu\in(0,1)$ there exist $\tau_\mu\in(0,1/4]$ and $c_\mu>0$ with the following
property. Let $V\in C(\overline{Q_1})$ be a nonnegative function which satisfies
$V_t\ge\Mm(D^2V)$ in $Q_1$ in the viscosity sense, and suppose that
\[
 \big|\{(x,t)\in Q_1\mid V(x,t)\ge1\}\big|\ge\mu\,|Q_1| .
\]
Then $V\ge c_\mu$ in $Q_{\tau_\mu}$.
\end{lemma}

For a proof of Lemma \ref{lem:measure} we refer to \cite[Proposition 2.3]{JS}. The proof
there is based on the weak Harnack inequality for nonnegative supersolutions, see \cite{Wa1}
and \cite{IS}, and on a growth lemma of Ferretti and Safonov, see \cite[Lemma 4.1]{FS}. In
\cite{JS} the result is stated for supersolutions of linear equations with measurable
coefficients, and with a strict inequality in the assumption. Lemma \ref{lem:measure} follows by
applying it with $\mu/2$ in place of $\mu$, since the two results on which the proof is based
hold for viscosity supersolutions of the inequality $V_t\ge\Mm(D^2V)$.

\subsection{The regularized matrices}

We fix a function $\chi\in C^\infty(\R)$ such that
\[
 0\le\chi\le1,\qquad\chi(s)=0\ \text{ for }s\le1,\qquad\chi(s)=1\ \text{ for }s\ge2,
 \qquad|\chi'|\le2,
\]
and we fix a unit vector $\bar e$. For $\eps>0$ and $\xi\in\Rn$ we let
\begin{equation}\label{Aeps}
 A_\eps(\xi)=\chi\Big(\frac{|\xi|}{\eps}\Big)\,A(\xi)
 +\Big(1-\chi\Big(\frac{|\xi|}{\eps}\Big)\Big)\,A(\bar e),
\end{equation}
where the first term is interpreted as zero when $\xi=0$.

\begin{lemma}\label{lem:Aeps}
Assume \eqref{A1}, \eqref{A2} and \eqref{A3}, and suppose in addition that $A$ is of class
$C^\infty$ in $\Rn\setminus\{0\}$. Then for every $\eps>0$ the following properties hold.
\begin{itemize}
\item[(i)] $A_\eps\in C^\infty(\Rn)$, and $\lambda I\le A_\eps(\xi)\le\Lambda I$ for every
$\xi\in\Rn$. Moreover, $A_\eps(\xi)$ belongs to the closed convex hull of the set
$\{A(e)\mid |e|=1\}$.
\item[(ii)] $A_\eps(\xi)=A(\xi)$ for $|\xi|\ge2\eps$, and $A_\eps(\xi)=A(\bar e)$ for
$|\xi|\le\eps$.
\item[(iii)] For every $\xi\ne0$ and every $s>0$ one has $A_\eps(s\,\xi)=A_{\eps/s}(\xi)$.
\item[(iv)] For every $\xi$ with $|\xi|\ge2\eps$ and every vector $h$,
\begin{equation}\label{dA}
 \big|\,D_\xi A_\eps(\xi)[h]\,\big|\le\frac{L_A}{|\xi|}\,|h|,\qquad\qquad
 D_\xi A_\eps(\xi)[\xi]=0 .
\end{equation}
\end{itemize}
Here $D_\xi A_\eps(\xi)[h]$ is the derivative of $A_\eps$ at $\xi$ in the direction $h$.
\end{lemma}

\begin{proof}
The function $\chi(|\xi|/\eps)$ vanishes for $|\xi|\le\eps$, and it is smooth elsewhere.
Hence $A_\eps$ is smooth. Since $A_\eps(\xi)$ is a convex combination of $A(\xi/|\xi|)$ and
$A(\bar e)$, the remaining assertions in (i) follow from \eqref{A1} and \eqref{A2}. The
property (ii) is clear. The property (iii) follows from \eqref{A1}, since
\[
 \chi\Big(\frac{s\,|\xi|}{\eps}\Big)=\chi\Big(\frac{|\xi|}{\eps/s}\Big)
 \qquad\text{and}\qquad A(s\,\xi)=A(\xi).
\]
To prove (iv), let $|\xi|\ge2\eps$. By (ii) we have $D_\xi A_\eps(\xi)=D_\xi A(\xi)$.
Differentiating the identity $A(\tau\xi)=A(\xi)$ with respect to $\tau$ at $\tau=1$ we obtain
$D_\xi A(\xi)[\xi]=0$. Let now $h\perp\xi$. Since $A(\xi)=A(\xi/|\xi|)$, the derivative of $A$
at $\xi$ in the direction $h$ equals $|\xi|^{-1}$ times the derivative of the restriction of
$A$ to the unit sphere at $\xi/|\xi|$ in the direction $h$. By \eqref{A3} the latter has norm
at most $L_A|h|$. Since every vector is the sum of a multiple of $\xi$ and of a vector
orthogonal to $\xi$, and the derivative in the direction of $\xi$ vanishes, we obtain
\eqref{dA}.

\end{proof}

\subsection{The linearized operator}

Let $\eps>0$, and let $v$ be a smooth solution of the regularized equation
\begin{equation}\label{eq:eps}
 v_t=\Tr\big(A_\eps(Dv)\,D^2v\big)
\end{equation}
in an open set $U\subset\R^{n+1}$. The linearized operator of \eqref{eq:eps} at $v$ is
\begin{equation}\label{lin}
 \Lin\psi=\Tr\big(A_\eps(Dv)\,D^2\psi\big)+\langle b,D\psi\rangle-\psi_t,
\end{equation}
where the vector field $b=(b_1,\dots,b_n)$ is given by
\begin{equation}\label{drift}
 b_k=\Tr\Big(\p_{\xi_k}A_\eps(Dv)\ D^2v\Big),\qquad k=1,\dots,n .
\end{equation}
We will often apply $\Lin$ to a product of two functions $f$ and
$g$. Since
\[
 D^2(fg)=f\,D^2g+g\,D^2f+Df\otimes Dg+Dg\otimes Df,
\]
and the matrix $A_\eps(Dv)$ is symmetric, we have
\[
 \Tr\big(A_\eps(Dv)\,D^2(fg)\big)=f\,\Tr\big(A_\eps(Dv)\,D^2g\big)
 +g\,\Tr\big(A_\eps(Dv)\,D^2f\big)+2\,\big\langle A_\eps(Dv)\,Df,Dg\big\rangle .
\]
On the other hand, the first-order term and the time derivative in \eqref{lin} obey the
ordinary Leibniz rule,
\[
 \langle b,D(fg)\rangle=f\,\langle b,Dg\rangle+g\,\langle b,Df\rangle,\qquad
 \p_t(fg)=f\,\p_tg+g\,\p_tf .
\]
Adding these identities we obtain the product rule
\begin{equation}\label{product}
 \Lin(fg)=f\,\Lin g+g\,\Lin f+2\,\big\langle A_\eps(Dv)\,Df,Dg\big\rangle .
\end{equation}

\begin{lemma}\label{lem:linid}
Let $v$ be a smooth solution of \eqref{eq:eps} in $U$, and let $X=D^2v$.
\begin{itemize}
\item[(i)] For every vector $e\in\Rn$ one has $\Lin\big(\langle Dv,e\rangle\big)=0$.
\item[(ii)] For every function $\Psi\in C^2(\Rn)$ one has
\begin{equation}\label{bochner2}
 \Lin\big(\Psi(Dv)\big)=\Tr\big(A_\eps(Dv)\,X\,\nabla^2\Psi(Dv)\,X\big).
\end{equation}
In particular,
\begin{equation}\label{bochner3}
 \Lin\big(|Dv|^2\big)=2\,\Tr\big(A_\eps(Dv)\,X^2\big)\ge2\lambda\,\|X\|^2,
\end{equation}
where $\|X\|^2=\Tr(X^2)$ is the sum of the squares of the entries of $X$.
\item[(iii)] $\Lin v=\langle b,Dv\rangle$. At the points where $|Dv|\ge2\eps$ one has
$\Lin v=0$ and
\begin{equation}\label{bbound}
 |b|\le\frac{\sqrt n\,L_A}{|Dv|}\,\|X\| .
\end{equation}
\end{itemize}
\end{lemma}

\begin{proof}
(i) Differentiating \eqref{eq:eps} with respect to $x_k$ we find
\[
 \p_t(v_k)=\Tr\big(A_\eps(Dv)\,D^2v_k\big)+\sum_{\ell=1}^n
 \Tr\Big(\p_{\xi_\ell}A_\eps(Dv)\,D^2v\Big)\,v_{k\ell},
\]
that is, $\Lin(v_k)=0$. Since $\Lin$ is linear, (i) follows.

(ii) Let $w=\Psi(Dv)$. Then
\begin{align*}
 w_i & =\sum_k\Psi_k(Dv)\,v_{ki},
 \\
 w_{ij} & =\sum_{k,\ell}\Psi_{k\ell}(Dv)\,v_{ki}\,v_{\ell j}+\sum_k\Psi_k(Dv)\,v_{kij},
 \\
 w_t & =\sum_k\Psi_k(Dv)\,v_{kt},
\end{align*}
where $\Psi_k$ and $\Psi_{k\ell}$ denote the derivatives of $\Psi$. Therefore
\[
 \Lin w=\Tr\big(A_\eps(Dv)\,X\,\nabla^2\Psi(Dv)\,X\big)+\sum_k\Psi_k(Dv)\,\Lin(v_k),
\]
and the last sum vanishes by (i). This proves \eqref{bochner2}. Choosing
$\Psi(\xi)=|\xi|^2$ we obtain the identity in \eqref{bochner3}. The inequality, instead, follows from
\eqref{A2}, since
\[
\Tr(A_\eps X^2)=\Tr(XA_\eps X)\ge\lambda\,\Tr(X^2).
\]

(iii) By \eqref{eq:eps}, we have
\[
\Lin v=\Tr(A_\eps D^2v)+\langle b,Dv\rangle-v_t=\langle b,Dv\rangle.
\]
At a point where $|Dv|\ge2\eps$, the second identity in \eqref{dA} gives
\[
 \langle b,Dv\rangle=\Tr\Big(D_\xi A_\eps(Dv)[Dv]\ D^2v\Big)=0 .
\]
Finally, for every $k$ we have
\[
|b_k|\le\|\p_{\xi_k}A_\eps(Dv)\|\,\|X\|\le\sqrt n\,|\p_{\xi_k}A_\eps(Dv)|\,\|X\|,
\]
where
$\|M\|$ is the Hilbert--Schmidt norm of a matrix $M$. By \eqref{dA}, we conclude
\[
 |b|\le\sup_{|h|=1}\Big|\sum_kh_k\,b_k\Big|
 =\sup_{|h|=1}\Big|\Tr\Big(D_\xi A_\eps(Dv)[h]\ X\Big)\Big|
 \le\frac{\sqrt n\,L_A}{|Dv|}\,\|X\|,
\]
which is \eqref{bbound}.

\end{proof}

\section{Regularization, Lipschitz estimate and H\"older estimate in time}\label{sec:approx}

In this section we set up the approximation scheme on which the proof of Theorem
\ref{thm:general} is based, and we prove the first two estimates for the approximating
solutions. We show that the regularized Dirichlet problems have smooth solutions, and that
these converge to the viscosity solution of \eqref{eq:A}. We then prove an interior bound for
the gradient, and a H\"older estimate in the time variable. All the estimates are independent
of the regularization parameter $\eps$.

\subsection{The regularized Dirichlet problem}

We begin with the existence of the approximating solutions, and with their convergence. In addition to \eqref{A1}, \eqref{A2} and \eqref{A3}, in
this subsection we assume that $A$
is of class $C^\infty$ in $\Rn\setminus\{0\}$. This assumption will be removed at the end of
the proof of Theorem \ref{thm:general}.

\begin{lemma}\label{lem:dirichlet}
Let $g\in C(\p_pQ_1)$ and $\eps>0$. There exists a unique function
$u^\eps\in C(\overline{Q_1})$, of class $C^\infty$ in $Q_1$, which solves
\begin{equation}\label{dirichlet}
 \begin{cases}
 u^\eps_t=\Tr\big(A_\eps(Du^\eps)\,D^2u^\eps\big) & \text{in }Q_1,\\
 u^\eps=g & \text{on }\p_pQ_1 .
 \end{cases}
\end{equation}
Moreover $\|u^\eps\|_{L^\infty(Q_1)}\le\|g\|_{L^\infty(\p_pQ_1)}$.
\end{lemma}

\begin{proof}
The equation in \eqref{dirichlet} is quasilinear and uniformly parabolic. Its coefficients
$A_\eps(\xi)$ are smooth and bounded, they depend only on the gradient, and there are no
lower-order terms. When $g$ is smooth and satisfies the compatibility conditions on
$\p B_1\times\{-1\}$, the existence of a smooth solution follows from the classical theory of
quasilinear parabolic equations, see \cite[Chapter VI]{LSU} and \cite[Chapter XII]{Li}. In
this case the gradient bound which is needed in the classical theory is obtained in two
steps. On the parabolic boundary it follows from the standard barrier construction, since the
equation is uniformly parabolic, its coefficients are bounded, and the lateral boundary of
$Q_1$ is smooth. In the interior it then follows from the maximum principle, since by Lemma
\ref{lem:linid}(i) every derivative $u^\eps_k$ solves the linear equation
$\Lin(u^\eps_k)=0$. For a general $g\in C(\p_pQ_1)$ we approximate $g$
uniformly by smooth compatible data $g_m$. By the maximum principle for the difference of two
smooth solutions, which solves a linear parabolic equation without zero-order term, the
corresponding solutions form a Cauchy sequence in $C(\overline{Q_1})$. The
solutions are bounded uniformly in $m$, and by Lemma \ref{lem:lip}, applied to suitable
rescalings and combined with Lemma \ref{lem:Aeps}(iii), their gradients are bounded on
compact subsets of $Q_1$ uniformly in $m$. The interior estimates of \cite[Chapter XII]{Li}
then hold uniformly in $m$, and therefore the limit is smooth in $Q_1$ and solves
\eqref{dirichlet}. Uniqueness and the bound on $\|u^\eps\|_{L^\infty(Q_1)}$ follow
from the maximum principle.

\end{proof}

We will also use the following uniform modulus of continuity up to the parabolic boundary. If in $Q_1$ the function
$w\in C(\overline{Q_1})$ satisfies the inequalities
\[
\Mm(D^2w)\le w_t\le\Mp(D^2w)
\]
 in
the viscosity sense, then the modulus of continuity of $w$ on $\overline{Q_1}$ is controlled by
$n$, $\lambda$, $\Lambda$, $\|w\|_{L^\infty(Q_1)}$ and the modulus of continuity of $w$ on
$\p_pQ_1$. Near the parabolic boundary this follows from the standard barrier construction for
uniformly parabolic equations in a cylinder with smooth lateral boundary, and in the interior
from Lemma \ref{lem:KS}, see \cite{Wa1} and \cite{IS}.

\begin{lemma}\label{lem:conv}
Let $g\in C(\p_pQ_1)$, and let $u^\eps$ be the solution of \eqref{dirichlet}. Then, as
$\eps\to0$, the functions $u^\eps$ converge uniformly in $\overline{Q_1}$ to the unique
viscosity solution $u\in C(\overline{Q_1})$ of \eqref{eq:A} in $Q_1$ such that $u=g$ on
$\p_pQ_1$.
\end{lemma}

\begin{proof}
By Lemma \ref{lem:Aeps}(i) and by \eqref{pucciv}, every $u^\eps$ satisfies the inequalities
$\Mm(D^2u^\eps)\le u^\eps_t\le\Mp(D^2u^\eps)$ in $Q_1$. By Lemma \ref{lem:dirichlet} and by the
remark preceding the present lemma, the family $\{u^\eps\}$ is bounded and equicontinuous on
$\overline{Q_1}$. Let $\eps_j\to0$ be a sequence such that $u^{\eps_j}$ converges uniformly in
$\overline{Q_1}$ to a function $u$. Then $u=g$ on $\p_pQ_1$. We claim that $u$ is a viscosity
solution of \eqref{eq:A} in $Q_1$. We verify the subsolution property, the supersolution
property being analogous.

Let $\psi$ be a test function such that $u-\psi$ has a local maximum at a point
$(x_0,t_0)\in Q_1$. Replacing $\psi$ with $\psi+|x-x_0|^4+(t-t_0)^2$ we may assume that the
maximum is strict. By the uniform convergence, there are points $(x_j,t_j)\to(x_0,t_0)$ at
which $u^{\eps_j}-\psi$ has a local maximum. Since $u^{\eps_j}$ is smooth, at $(x_j,t_j)$ we
have
\[
 Du^{\eps_j}=D\psi,\qquad D^2u^{\eps_j}\le D^2\psi,\qquad u^{\eps_j}_t\ge\psi_t,
\]
where the last relation is an equality when $t_j<0$. Since $A_{\eps_j}\ge0$, we obtain at
$(x_j,t_j)$
\begin{equation}\label{stab}
 \psi_t\le\Tr\big(A_{\eps_j}(D\psi)\,D^2\psi\big).
\end{equation}
Suppose first that $D\psi(x_0,t_0)\ne0$. For $j$ large we have
$|D\psi(x_j,t_j)|\ge2\eps_j$, and then $A_{\eps_j}(D\psi)=A(D\psi)$ by Lemma
\ref{lem:Aeps}(ii). Letting $j\to\infty$ in \eqref{stab}, and using the continuity of $A$ away
from the origin, we obtain $\psi_t\le\Tr(A(D\psi)D^2\psi)$ at $(x_0,t_0)$. Suppose now that
$D\psi(x_0,t_0)=0$. By Lemma \ref{lem:Aeps}(i), the matrix $A_{\eps_j}(D\psi(x_j,t_j))$ belongs
to the closed convex hull of $\{A(e)\mid |e|=1\}$, and therefore
\[
 \Tr\big(A_{\eps_j}(D\psi)\,D^2\psi\big)\le\max_{|e|=1}\Tr\big(A(e)\,D^2\psi\big)
 \qquad\text{at }(x_j,t_j).
\]
Letting $j\to\infty$ we obtain $\psi_t\le\max_{|e|=1}\Tr(A(e)D^2\psi)$ at $(x_0,t_0)$. This
proves the claim.

By Lemma \ref{lem:unique} the limit $u$ does not depend on the sequence $\eps_j$. Hence the
whole family $u^\eps$ converges to $u$.

\end{proof}

\subsection{The Lipschitz estimate}

We next prove an interior bound for the gradient of the solutions of the regularized
equations. The proof is based on Bernstein's method. We apply the linearized operator to a
combination of $|Dv|^2$, multiplied by a cutoff function, and of $v^2$. The identity
\eqref{bochner3} provides a positive term which contains the second derivatives of $v$, and
the bound \eqref{bbound} for the drift allows us to absorb the terms in which the cutoff
function is differentiated. This is the first of the two places where the assumption
\eqref{A3} is used.

\begin{lemma}\label{lem:lip}
There exists a constant $L_0\ge1$, depending only on $n$, $\lambda$, $\Lambda$ and $L_A$, with
the following property. Let $0<\eps\le1$, and let $v\in C(\overline{Q_1})$ be a function of
class $C^\infty$ in $Q_1$ which solves \eqref{eq:eps} in $Q_1$ and satisfies $|v|\le1$. Then
\[
 |Dv|\le L_0\qquad\text{in }Q_{3/4}.
\]
\end{lemma}

\begin{proof}
We fix a function $\eta_0\in C^\infty_c(B_1)$ such that $0\le\eta_0\le1$ and $\eta_0=1$ in
$B_{3/4}$, and a function $\theta\in C^\infty(\R)$ such that $0\le\theta\le1$, $\theta(t)=0$
for $t\le-15/16$ and $\theta(t)=1$ for $t\ge-9/16$. We let $\zeta(x,t)=\eta_0(x)\,\theta(t)$.
Then $\zeta$ vanishes in a neighborhood of $\p_pQ_1$ in $\overline{Q_1}$, and $\zeta=1$ in
$Q_{3/4}$. We denote by $C_1$ a constant such that
\[
 |D\zeta|\le C_1,\qquad|\Tr(M\,D^2(\zeta^2))|\le C_1,\qquad|\p_t(\zeta^2)|\le C_1
\]
for every matrix $M$ with $\lambda I\le M\le\Lambda I$. The constant $C_1$ depends only on
$n$ and $\Lambda$.

For a number $\mu>0$ to be chosen, we consider the function
\[
 \psi=\zeta^2\,g+\mu\,v^2,\qquad\text{where}\quad g=\frac12\,|Dv|^2 .
\]
It is continuous in $\overline{Q_1}$, if we let $\zeta^2g=0$ where $\zeta=0$. Let $(x_1,t_1)$
be a point of $\overline{Q_1}$ at which $\psi$ attains its maximum.

We claim that if $\mu$ is suitably chosen, then at $(x_1,t_1)$ either $\zeta=0$, or
$|Dv|\le3\eps$. Suppose that this is not the case. Then $(x_1,t_1)\in Q_1$, and since the
maximum is attained there,
\[
 D\psi=0,\qquad D^2\psi\le0,\qquad\psi_t\ge0\qquad\text{at }(x_1,t_1).
\]
Hence $\Lin\psi\le0$ at $(x_1,t_1)$. On the other hand, at this point $|Dv|>3\eps$, and we
can use Lemma \ref{lem:linid}. Let $X=D^2v$. By \eqref{product},
\[
 \Lin\psi=\zeta^2\,\Lin g+g\,\Lin(\zeta^2)
 +2\,\big\langle A_\eps(Dv)\,D(\zeta^2),Dg\big\rangle+\mu\,\Lin(v^2).
\]
We estimate the four terms. By \eqref{bochner3},
\[
 \zeta^2\,\Lin g\ge\lambda\,\zeta^2\,\|X\|^2 .
\]
By the definition of $\Lin$ and by \eqref{bbound},
\[
 g\,\Lin(\zeta^2)\ge-C_1\,|Dv|^2-\frac{|Dv|^2}{2}\cdot\frac{\sqrt n\,L_A\,\|X\|}{|Dv|}\cdot
 2\,\zeta\,|D\zeta|\ge-C_1\,|Dv|^2-\sqrt n\,L_A\,C_1\,\zeta\,\|X\|\,|Dv| .
\]
Since $Dg=X\,Dv$,
\[
 2\,\big\langle A_\eps(Dv)\,D(\zeta^2),Dg\big\rangle
 =4\,\zeta\,\big\langle A_\eps(Dv)\,D\zeta,X\,Dv\big\rangle
 \ge-4\,\Lambda\,C_1\,\zeta\,\|X\|\,|Dv| .
\]
Finally, by \eqref{product} and Lemma \ref{lem:linid}(iii),
\[
 \Lin(v^2)=2v\,\Lin v+2\,\big\langle A_\eps(Dv)\,Dv,Dv\big\rangle\ge2\lambda\,|Dv|^2 .
\]
Let $C_2=(\sqrt n\,L_A+4\Lambda)\,C_1$. Adding the four estimates, and using the inequality
\[
 C_2\,\zeta\,\|X\|\,|Dv|\le\lambda\,\zeta^2\,\|X\|^2+\frac{C_2^2}{4\lambda}\,|Dv|^2,
\]
we find
\[
 \Lin\psi\ge\Big(2\mu\lambda-C_1-\frac{C_2^2}{4\lambda}\Big)\,|Dv|^2 .
\]
We now choose
\[
 \mu=\frac1\lambda\,\Big(1+C_1+\frac{C_2^2}{4\lambda}\Big).
\]
Then $\Lin\psi\ge|Dv|^2>0$ at $(x_1,t_1)$, a contradiction. This proves the claim.

By the claim, and since $|v|\le1$ and $\eps\le1$, we have
\[
 \max_{\overline{Q_1}}\psi\le\frac{9\,\eps^2}{2}+\mu\le5+\mu .
\]
In $Q_{3/4}$ we have $\zeta=1$, and therefore $|Dv|^2\le2\,(5+\mu)$ there. The lemma follows
with $L_0=\sqrt{2\,(5+\mu)}$.

\end{proof}

\subsection{H\"older continuity in time}

A function which is Lipschitz continuous in the space variable, and which satisfies a
uniformly parabolic equation, is H\"older continuous of order $1/2$ in the time variable.
This was proved by Gilding for linear parabolic equations with continuous coefficients, see
the theorem on p.~104 of \cite{Gil}. More generally, he showed that H\"older continuity of
order $\alpha\in(0,1]$ in the space variable implies H\"older continuity of order $\alpha/2$ in
the time variable. For completeness, in the next lemma we give a proof with an explicit
constant, for functions which satisfy the two inequalities \eqref{pucciv}. The lemma will be applied to the
solutions of the regularized equations, and to the differences between such solutions and
linear functions of $x$.

\begin{lemma}\label{lem:time}
Let $f\in C(\overline{Q_1})$ have continuous derivatives $f_t$, $Df$ and $D^2f$ in $Q_1$, and
suppose that
\[
 \Mm(D^2f)\le f_t\le\Mp(D^2f)\qquad\text{in }Q_1,
\]
and that
\[
 |f(x,t)-f(y,t)|\le L\,|x-y|\qquad\text{for }(x,t),(y,t)\in Q_1 .
\]
Then for every $x_0\in B_{1/2}$ and every $-1/4\le s<t\le0$
\begin{equation}\label{timeholder}
 |f(x_0,t)-f(x_0,s)|\le C_T\,L\,(t-s)^{1/2},\qquad\text{where}\quad
 C_T=3\,(8n\Lambda+1)\sqrt{8n\Lambda}\, .
\end{equation}
\end{lemma}

\begin{proof}
We first assume that
\[
 t-s\le T_*=\frac{1}{32\,n\Lambda}\,,
\]
and we let $d=\sqrt{8n\Lambda\,(t-s)}$, so that $d\le1/2$. The set
\[
 D=B_d(x_0)\times(s,t]
\]
is contained in $Q_1$. We let
\[
 G=\max_{\overline D}\big(f-f(x_0,s)\big)\ge0,
\]
and we consider the function
\[
 h(x,\tau)=f(x_0,s)+L\,d+G\,\frac{|x-x_0|^2}{d^2}+2n\Lambda\,G\,\frac{\tau-s}{d^2}.
\]
We have $D^2h=(2G/d^2)\,I$, so that
\[
 h_\tau=\frac{2n\Lambda\,G}{d^2}=\Mp(D^2h).
\]
When $\tau=s$ we have $h\ge f(x_0,s)+L\,|x-x_0|\ge f(x,s)$. When $|x-x_0|=d$ we have
$h\ge f(x_0,s)+G\ge f(x,\tau)$. Let $\sigma>0$, and let $h_\sigma=h+\sigma\,(1+\tau-s)$. If
$f-h_\sigma$ had a positive maximum on $\overline D$, it would be attained at a point of $D$,
since $f-h_\sigma<0$ on the parabolic boundary of $D$. At this point we would have
$D^2f\le D^2h_\sigma$ and $f_\tau\ge\p_\tau h_\sigma$, and therefore
\[
 f_\tau\ge h_\tau+\sigma>\Mp(D^2h)\ge\Mp(D^2f)\ge f_\tau,
\]
which is impossible. Letting $\sigma\to0$ we conclude that $f\le h$ in $\overline D$.

Let now $(x,\tau)\in\overline D$. If $|x-x_0|\le d/2$, then, since $\tau-s\le d^2/(8n\Lambda)$,
\[
 f(x,\tau)-f(x_0,s)\le L\,d+\frac G4+\frac G4=L\,d+\frac G2 .
\]
If $d/2<|x-x_0|\le d$, we let $x'=x_0+\frac d2\,\frac{x-x_0}{|x-x_0|}$. Then
$|x-x'|\le d/2$, and the Lipschitz bound gives
\[
 f(x,\tau)-f(x_0,s)\le f(x',\tau)-f(x_0,s)+\frac{L\,d}{2}\le\frac32\,L\,d+\frac G2 .
\]
Taking the maximum over $\overline D$ we obtain $G\le\frac32Ld+\frac G2$, that is,
$G\le3Ld$. In particular,
\[
 f(x_0,t)-f(x_0,s)\le3L\sqrt{8n\Lambda}\ (t-s)^{1/2}.
\]
The function $-f$ satisfies the same assumptions as $f$, since $\Mp(-X)=-\Mm(X)$. Applying the
previous inequality to $-f$ we obtain the reverse inequality.

If $t-s>T_*$, we divide $[s,t]$ into $N$ intervals of equal length not larger than $T_*$,
with $N\le1+(t-s)/T_*\le8n\Lambda+1$. Applying the previous estimate on each interval, and
using the fact that the length of each interval does not exceed $t-s$, we obtain
\eqref{timeholder}.

\end{proof}

\section{The two alternatives}\label{sec:alt}

This section contains the core of the proof. We consider a solution $v$ of a regularized
equation whose gradient is bounded by one in $Q_1$, and we prove that one of two
possibilities must occur:
\begin{itemize}
\item[(i)] Either the gradient of $v$ is bounded by a constant strictly
smaller than one in a smaller cylinder, 
\item[(ii)] or $v$ is close to a linear function whose slope has
length one. 
\end{itemize}
The first alternative is based on the subsolution property in Lemma
\ref{lem:sub}, the second one on a compactness argument.

Throughout this section $A$ satisfies \eqref{A1}, \eqref{A2} and \eqref{A3}, and it is of
class $C^\infty$ in $\Rn\setminus\{0\}$. We consider functions $v$ with the following
properties:
\begin{equation}\label{S}
v\in C^\infty\big(\overline{Q_1}\big),\quad
 v_t=\Tr\big(A_\eps(Dv)\,D^2v\big)\ \ \text{in }Q_1\ \ \text{for some }\eps\in(0,1],\quad
 |Dv|\le1\quad\text{in }Q_1.
\end{equation}
Here $v\in C^\infty(\overline{Q_1})$ means that all the derivatives of $v$ are continuous up
to the boundary of $Q_1$.
All constants in this section depend only on $n$, $\lambda$, $\Lambda$ and $L_A$, and on the
parameters which are explicitly indicated. In particular they do not depend on $\eps$, nor
on the particular matrix $A$ which satisfies \eqref{A1}, \eqref{A2} and \eqref{A3}.

\subsection{A subsolution in the region where the gradient is large}

The next lemma adapts to the equation \eqref{eq:A} an argument in the proof of
\cite[Lemma 4.1]{JS}. It rests
on the identities in Lemma \ref{lem:linid}, which were first found in \cite{Ga}.

\begin{lemma}\label{lem:sub}
Let $v$ satisfy \eqref{S}, let $0<\ell<1$ and suppose that $\eps\le \ell/8$. Let $e$ be a unit
vector, and let
\[
 w=\langle Dv,e\rangle-\ell+\rho\,|Dv|^2,\qquad\text{where}\quad\rho=\frac \ell4 .
\]
Let
\begin{equation}\label{K}
 K=\frac{2\,n\,L_A^2}{\lambda^2\,\ell^3}\,,\qquad\qquad
 \widehat w=\frac{e^{Kw}-1}{K}\,.
\end{equation}
Then the function $\widehat w^+=\max\{\widehat w,0\}$ satisfies
\[
 \p_t\widehat w^+\le\Mp\big(D^2\widehat w^+\big)\qquad\text{in }Q_1
\]
in the viscosity sense.
\end{lemma}

\begin{proof}
Let 
\[
U=\{(x,t)\in Q_1\mid w(x,t)>-\ell/4\}.
\]
Since by the assumption we have $|Dv|\le1$, by the definition of $\rho$, we have in $U$
\[
 \langle Dv,e\rangle>\ell-\frac \ell4-\rho\,|Dv|^2\ge\frac \ell2,
\]
and therefore
\begin{equation}\label{gradU}
 |Dv|\ge\frac \ell2\ge4\,\eps\qquad\text{in }U .
\end{equation}
We work in $U$, and we let $X=D^2v$. By Lemma \ref{lem:linid}(i) and \eqref{bochner3},
\[
 \Lin w=\Lin\big(\langle Dv,e\rangle\big)+\rho\,\Lin\big(|Dv|^2\big)
 \ge2\rho\lambda\,\|X\|^2=\frac{\ell\lambda}{2}\,\|X\|^2 .
\]
By the definition \eqref{lin} of $\Lin$ this means that
\[
 w_t-\Tr\big(A_\eps(Dv)\,D^2w\big)\le\langle b,Dw\rangle-\frac{\ell\lambda}{2}\,\|X\|^2 .
\]
By \eqref{bbound} and \eqref{gradU}, $|b|\le2\sqrt n\,L_A\,\|X\|/\ell$. Hence
\[
 \langle b,Dw\rangle\le\frac{2\sqrt n\,L_A}{\ell}\,\|X\|\,|Dw|
 \le\frac{\ell\lambda}{2}\,\|X\|^2+\frac{2\,n\,L_A^2}{\lambda\,\ell^3}\,|Dw|^2,
\]
and we conclude that
\begin{equation}\label{wsub}
 w_t-\Tr\big(A_\eps(Dv)\,D^2w\big)\le\lambda K\,|Dw|^2\qquad\text{in }U .
\end{equation}
We now compute
\[
 \widehat w_t=e^{Kw}\,w_t,\qquad
 D^2\widehat w=e^{Kw}\,\big(D^2w+K\,Dw\otimes Dw\big).
\]
By \eqref{A2},
\[
 \Tr\big(A_\eps(Dv)\,D^2\widehat w\big)\ge e^{Kw}\,
 \Big(\Tr\big(A_\eps(Dv)\,D^2w\big)+\lambda K\,|Dw|^2\Big),
\]
and by \eqref{wsub} we obtain
\[
 \widehat w_t\le\Tr\big(A_\eps(Dv)\,D^2\widehat w\big)\le\Mp\big(D^2\widehat w\big)
 \qquad\text{in }U .
\]
Thus $\widehat w$ is a classical subsolution of $\p_t\widehat w=\Mp(D^2\widehat w)$ in $U$. The
constant function $0$ is also a subsolution, and the maximum of two viscosity subsolutions is
a viscosity subsolution. Hence $\widehat w^+$ is a viscosity subsolution in $U$. In the open
set $\{w<0\}$ we have $\widehat w^+=0$. Since the two open sets $U$ and $\{w<0\}$ cover $Q_1$,
and the viscosity inequalities are local, $\widehat w^+$ is a viscosity subsolution in $Q_1$.

\end{proof}

\subsection{The first alternative: decay of the gradient}

We now combine Lemma \ref{lem:sub} with Lemma \ref{lem:measure}. Suppose that, for every
direction $e$, the derivative $\langle Dv,e\rangle$ stays below the level $\ell<1$ on a fixed
fraction of $Q_1$. The function constructed in Lemma \ref{lem:sub} then gives rise to a
nonnegative supersolution which is not smaller than one on a set of positive measure. By
Lemma \ref{lem:measure} this supersolution is bounded from below in a smaller cylinder, and
this means that $\langle Dv,e\rangle$ is bounded away from one there. Since the direction $e$
is arbitrary, we obtain an improved bound for $|Dv|$.

\begin{lemma}\label{lem:decay}
For every $\ell\in(0,1)$ and $\mu\in(0,1)$ there exist $\tau\in(0,1/4]$ and $\delta\in(0,1/4)$,
depending only on $n$, $\lambda$, $\Lambda$, $L_A$, $\ell$ and $\mu$, with the following
property. Let $v$ satisfy \eqref{S} with $\eps\le \ell/8$, and suppose that for every unit vector
$e$
\begin{equation}\label{alt1}
 \big|\{(x,t)\in Q_1\mid \langle Dv(x,t),e\rangle\le \ell\}\big|\ge\mu\,|Q_1| .
\end{equation}
Then $|Dv|\le1-\delta$ in $Q_\tau$. The same conclusion holds if $\delta$ is replaced by any
smaller positive number.
\end{lemma}

\begin{proof}
Let $\rho$, $K$, $w$ and $\widehat w$ be as in Lemma \ref{lem:sub}, for a fixed unit vector
$e$. Since $|Dv|\le1$,
\[
 w\le m,\qquad\text{where}\quad m=1-\ell+\rho .
\]
We let
\[
 \widehat m=\frac{e^{Km}-1}{K},\qquad\qquad
 \gamma_0=\frac{e^{Km}-e^{K\rho}}{K}>0,
\]
where $\gamma_0>0$ because $m-\rho=1-\ell>0$. The function
\[
 V=\frac{\widehat m-\widehat w^+}{\gamma_0}
\]
is nonnegative and continuous in $\overline{Q_1}$. By Lemma \ref{lem:sub} and by the identity
$\Mp(-Y)=-\Mm(Y)$, it satisfies $V_t\ge\Mm(D^2V)$ in $Q_1$ in the viscosity sense. At a point
where $\langle Dv,e\rangle\le \ell$ we have $w\le\rho\,|Dv|^2\le\rho$, hence
$\widehat w^+\le(e^{K\rho}-1)/K$, and therefore $V\ge1$. By \eqref{alt1}, the set where
$V\ge1$ has measure at least $\mu|Q_1|$. Lemma \ref{lem:measure} gives $V\ge c_\mu$ in
$Q_{\tau_\mu}$. We may assume that $c_\mu\le1$. Thus
\[
 \widehat w^+\le\widehat m-c_\mu\,\gamma_0\qquad\text{in }Q_{\tau_\mu}.
\]
At the points where $w>0$ this inequality reads $e^{Kw}\le e^{Km}-c_\mu K\gamma_0$, that is,
\[
 w\le m-\delta_1,\qquad\text{where}\quad
 \delta_1=-\frac1K\,\log\Big(1-c_\mu\,\big(1-e^{-K(m-\rho)}\big)\Big)>0 .
\]
We have $\delta_1\le m$, since $e^{Km}-c_\mu K\gamma_0\ge e^{K\rho}\ge1$. Hence $w\le m-\delta_1$
holds also at the points where $w\le0$. Recalling the definitions of $w$ and $m$, we have
proved that
\begin{equation}\label{ve}
 \langle Dv,e\rangle\le1+\rho\,\big(1-|Dv|^2\big)-\delta_1\qquad\text{in }Q_{\tau_\mu}.
\end{equation}
The constant $\delta_1$ does not depend on $e$, and \eqref{ve} holds for every unit vector $e$.
Let $(x,t)\in Q_{\tau_\mu}$ be a point where $Dv\ne0$, and let $s=|Dv(x,t)|\le1$. Choosing
$e=Dv(x,t)/s$ in \eqref{ve} we find $s\le1+\rho(1-s^2)-\delta_1$, that is,
\[
 (1-s)\,\big(1+\rho\,(1+s)\big)\ge\delta_1 .
\]
Since $\rho\le1/4$, this gives $1-s\ge\delta_1/2$. The lemma follows with $\tau=\tau_\mu$ and
$\delta=\min\{\delta_1/2,1/8\}$.

\end{proof}

\subsection{The second alternative: closeness to a linear function}

We first recall an elementary fact.

\begin{lemma}\label{lem:const}
Let $a<b$, and let $c\in C([a,b])$ have the following property. For every $t_0\in(a,b)$ and
every $\varphi\in C^1$ such that $c-\varphi$ has a local maximum at $t_0$ one has
$\varphi'(t_0)\le0$, and for every $\varphi\in C^1$ such that $c-\varphi$ has a local minimum
at $t_0$ one has $\varphi'(t_0)\ge0$. Then $c$ is constant.
\end{lemma}

\begin{proof}
Suppose that $c(t_2)>c(t_1)$ for some $a<t_1<t_2<b$. We fix $t_3\in(t_2,b)$, and we choose
$\kappa>0$ and $\nu>0$ so small that the function
\[
 G(t)=c(t)-\kappa\,t-\frac{\nu}{t_3-t},\qquad t\in[t_1,t_3),
\]
satisfies $G(t_2)>G(t_1)$. Since $G(t)\to-\infty$ as $t\to t_3$, the function $G$ attains its
maximum on $[t_1,t_3)$ at a point $t_*\in(t_1,t_3)$. Then $c-\varphi$ has a local maximum at
$t_*$, where $\varphi(t)=\kappa\,t+\nu/(t_3-t)$, and
\[
 \varphi'(t_*)=\kappa+\frac{\nu}{(t_3-t_*)^2}>0,
\]
a contradiction. Hence $c$ is nonincreasing in $(a,b)$. In the same way one proves that $c$ is
nondecreasing. By continuity, $c$ is constant on $[a,b]$.

\end{proof}

\begin{lemma}\label{lem:flat}
For every $\eta>0$ there exists $\sigma>0$, depending only on $n$, $\Lambda$ and $\eta$, with
the following property. Let $v$ satisfy \eqref{S} with $\eps\le1/8$, let $e$ be a unit vector,
and suppose that
\begin{equation}\label{L2}
 \int_{Q_1}|Dv-e|^2\,dx\,dt\le\sigma\,|Q_1| .
\end{equation}
Then
\[
 \big|v(x,t)-v(0,0)-\langle e,x\rangle\big|\le\eta\qquad\text{for every }(x,t)\in Q_{1/4}.
\]
\end{lemma}

\begin{proof}
Suppose that the lemma is false. Then there exist $\eta>0$ and, for every $j\in\N$, a matrix
$A_j$ which satisfies \eqref{A1}, \eqref{A2}, \eqref{A3} and is smooth away from the origin, a
number $\eps_j\in(0,1/8]$, a function $v_j$ which satisfies \eqref{S} with $A_j$ and $\eps_j$,
and a unit vector $e_j$, such that
\[
 \int_{Q_1}|Dv_j-e_j|^2\,dx\,dt\le\frac{|Q_1|}{j}\qquad\text{and}\qquad
 \sup_{Q_{1/4}}\big|v_j-v_j(0,0)-\langle e_j,x\rangle\big|>\eta .
\]
Let $f_j=v_j-v_j(0,0)$. By \eqref{pucciv}, Lemma \ref{lem:time} applies to $f_j$ with $L=1$.
Hence, for $(x,t)\in Q_{1/2}$,
\[
 |f_j(x,t)|\le|f_j(x,t)-f_j(0,t)|+|f_j(0,t)-f_j(0,0)|\le\frac12+\frac{C_T}{2},
\]
and the functions $f_j$ are equicontinuous on $\overline{Q_{1/2}}$. Passing to a subsequence,
we may assume that $f_j$ converges uniformly on $\overline{Q_{1/2}}$ to a function $f$, and
that $e_j\to e$. Since $|Df_j|\le1$, the gradients $Df_j$ converge to $Df$ in the weak-$*$
topology of $L^\infty(Q_{1/2})$. On the other hand $Df_j\to e$ in $L^2(Q_{1/2})$. Hence $Df=e$
almost everywhere in $Q_{1/2}$. Since $f$ is continuous, we conclude that
\[
 f(x,t)=\langle e,x\rangle+c(t)\qquad\text{in }\overline{Q_{1/2}},
\]
for a continuous function $c$ on $[-1/4,0]$ such that $c(0)=0$.

We claim that $c$ satisfies the assumptions of Lemma \ref{lem:const} on $[-1/4,0]$. Let
$t_0\in(-1/4,0)$, and let $\varphi\in C^1$ be such that $c-\varphi$ has a local maximum at
$t_0$. The function
\[
 \Psi(x,t)=\langle e,x\rangle+\varphi(t)+|x|^4+(t-t_0)^2
\]
is such that $f-\Psi$ has a strict local maximum at $(0,t_0)$. By the uniform convergence,
there are points $(x_j,t_j)\to(0,t_0)$ at which $f_j-\Psi$ has a local maximum. At these
points, since $f_j$ is smooth,
\[
 \p_tf_j=\Psi_t=\varphi'(t_j)+2\,(t_j-t_0),\qquad D^2f_j\le D^2\Psi=4|x_j|^2I+8\,x_j\otimes x_j .
\]
Using the equation and \eqref{A2}, we obtain
\[
 \varphi'(t_j)+2\,(t_j-t_0)=\Tr\big(A_{j,\eps_j}(Dv_j)\,D^2f_j\big)
 \le\Tr\big(A_{j,\eps_j}(Dv_j)\,D^2\Psi\big)\le12\,n\Lambda\,|x_j|^2 .
\]
Letting $j\to\infty$ we find $\varphi'(t_0)\le0$. In the same way, if $c-\varphi$ has a local
minimum at $t_0$, then $\varphi'(t_0)\ge0$. This proves the claim. By Lemma \ref{lem:const},
$c$ is constant, and since $c(0)=0$ we have $f(x,t)=\langle e,x\rangle$ in
$\overline{Q_{1/2}}$. Then
\[
 \sup_{Q_{1/4}}\big|f_j-\langle e_j,x\rangle\big|
 \le\sup_{Q_{1/2}}|f_j-f|+\frac{|e_j-e|}{4}\longrightarrow0,
\]
which contradicts the choice of the sequence.

\end{proof}

\section{Solutions close to a linear function}\label{sec:flat}

In this section we study the solutions of the regularized equations which are close to a
linear function with nonvanishing slope. Near such a function the gradient stays away from
the origin, where the coefficients are continuous, and the equation is a small perturbation
of an equation with constant coefficients. We prove that the distance from a suitable linear
function improves by a fixed factor when we pass to a smaller cylinder, and we then iterate
this property to obtain a $C^{1,\alpha}$ estimate at the origin. As before, $A$ satisfies \eqref{A1}, \eqref{A2} and \eqref{A3}, and it is of class
$C^\infty$ in $\Rn\setminus\{0\}$. The constants depend only on $n$, $\lambda$, $\Lambda$ and
$L_A$.

We will use the following classical fact. If $M$ is a constant matrix with
$\lambda I\le M\le\Lambda I$, then every viscosity solution $w\in C(\overline{Q_{1/2}})$ of
$w_t=\Tr(M\,D^2w)$ in $Q_{1/2}$ with $|w|\le1$ is smooth, and
\begin{equation}\label{constcoeff}
 |Dw|+|D^2w|+|w_t|\le C_3\qquad\text{in }Q_{1/4},
\end{equation}
with $C_3$ depending only on $n$, $\lambda$ and $\Lambda$. Indeed, after the linear change of
variables $x=M^{1/2}y$ the equation becomes the heat equation.

\begin{lemma}\label{lem:improve}
There exist $\eta_1\in(0,1)$, $\rho_0\in(0,1/4]$ and $C_4\ge1$ with the following property. Let
$\eps\in(0,1/8]$, and let $v$ be a smooth solution of \eqref{eq:eps} in $Q_1$. Let
$P(x)=a+\langle q,x\rangle$ with $1/2\le|q|\le2$, and suppose that
\[
 |v-P|\le\eta\quad\text{in }Q_1,\qquad\text{for some }0<\eta\le\eta_1 .
\]
Then there exists $P'(x)=a'+\langle q',x\rangle$ such that
\[
 |a'-a|+|q'-q|\le C_4\,\eta\qquad\text{and}\qquad
 |v-P'|\le\eta\,\rho_0^{3/2}\quad\text{in }Q_{\rho_0} .
\]
\end{lemma}

\begin{proof}
Let $C_3$ be the constant in \eqref{constcoeff}. We let
\[
 \rho_0=\min\Big\{\frac14,\frac{1}{64\,C_3^2}\Big\},\qquad\qquad C_4=1+C_3,
\]
so that $2C_3\rho_0^2\le\frac12\rho_0^{3/2}$. Suppose that the lemma is false for every choice of
$\eta_1$. Then for every $j$ there are a matrix $A_j$ which satisfies \eqref{A1}, \eqref{A2},
\eqref{A3} and is smooth away from the origin, a number $\eps_j\in(0,1/8]$, a smooth solution
$v_j$ of $\p_tv_j=\Tr(A_{j,\eps_j}(Dv_j)D^2v_j)$ in $Q_1$, a linear function
$P_j=a_j+\langle q_j,x\rangle$ with $1/2\le|q_j|\le2$, and a number $\eta_j\in(0,1/j]$, such
that $|v_j-P_j|\le\eta_j$ in $Q_1$, and the conclusion fails.

Let $w_j=(v_j-P_j)/\eta_j$. Then $|w_j|\le1$, and since $D^2w_j=D^2v_j/\eta_j$,
\[
 \p_tw_j=\Tr\big(A_{j,\eps_j}(Dv_j)\,D^2w_j\big).
\]
By \eqref{pucciv} and Lemma \ref{lem:KS}, applied after rescaling in the cylinders
$Q_{1/4}(x,t)$ with $(x,t)\in\overline{Q_{1/2}}$, whose closures are contained in $Q_1$, the
functions $w_j$ are equicontinuous on $\overline{Q_{1/2}}$. The matrices $A_j$ restricted to the unit sphere are uniformly bounded
and uniformly Lipschitz. Passing to a subsequence, we may assume that $w_j\to w$ uniformly on
$\overline{Q_{1/2}}$, that $q_j\to q$ with $1/2\le|q|\le2$, and that $A_j\to A_\infty$
uniformly on the unit sphere. The matrix $A_\infty(q)$ satisfies
$\lambda I\le A_\infty(q)\le\Lambda I$.

We claim that $w$ is a viscosity solution of $w_t=\Tr(A_\infty(q)\,D^2w)$ in $Q_{1/2}$. Let
$\psi$ be a test function such that $w-\psi$ has a strict local maximum at
$(x_0,t_0)\in Q_{1/2}$. There are points $(x_j,t_j)\to(x_0,t_0)$ at which $w_j-\psi$ has a
local maximum. Then $v_j-P_j-\eta_j\psi$ has a local maximum at $(x_j,t_j)$, and at this
point
\[
 Dv_j=q_j+\eta_j\,D\psi,\qquad D^2v_j\le\eta_j\,D^2\psi,\qquad\p_tv_j=\eta_j\,\psi_t ,
\]
where the last relation becomes $\p_tv_j\ge\eta_j\psi_t$ if $t_j=0$. Hence
\[
 \psi_t\le\Tr\big(A_{j,\eps_j}(q_j+\eta_jD\psi)\,D^2\psi\big)\qquad\text{at }(x_j,t_j).
\]
For $j$ large we have $|q_j+\eta_jD\psi|\ge1/4\ge2\eps_j$, so that
$A_{j,\eps_j}(q_j+\eta_jD\psi)=A_j(q_j+\eta_jD\psi)$. By \eqref{A1}, \eqref{A3} and the uniform
convergence of $A_j$, this matrix converges to $A_\infty(q)$. We obtain
$\psi_t\le\Tr(A_\infty(q)D^2\psi)$ at $(x_0,t_0)$. The reverse inequality at a local minimum is
proved in the same way, and the claim is proved.

By \eqref{constcoeff} the function $w$ is smooth and satisfies $|Dw(0,0)|\le C_3$ and, for
$(x,t)\in Q_r$ with $r\le1/4$,
\[
 \big|w(x,t)-w(0,0)-\langle Dw(0,0),x\rangle\big|
 \le\frac{C_3}{2}\,|x|^2+C_3\,|t|\le2C_3\,r^2 .
\]
We let
\[
 P'_j(x)=P_j(x)+\eta_j\,\big(w(0,0)+\langle Dw(0,0),x\rangle\big).
\]
Then the difference between the coefficients of $P'_j$ and of $P_j$ is at most
$\eta_j(1+C_3)=C_4\eta_j$. Moreover, in $Q_{\rho_0}$,
\[
 |v_j-P'_j|=\eta_j\,\big|w_j-w(0,0)-\langle Dw(0,0),x\rangle\big|
 \le\eta_j\,\Big(\sup_{Q_{\rho_0}}|w_j-w|+\frac12\,\rho_0^{3/2}\Big),
\]
which is smaller than $\eta_j\,\rho_0^{3/2}$ for $j$ large. Thus the conclusion of the lemma
holds for $v_j$, a contradiction.

\end{proof}

\begin{lemma}\label{lem:iterate}
There exist $\eta_2\in(0,1)$ and $C_5\ge1$ with the following property. Let $\eps\in(0,1/8]$,
let $v$ be a smooth solution of \eqref{eq:eps} in $Q_1$, and let $q_0$ be a unit vector.
Suppose that
\[
 \big|v(x,t)-\langle q_0,x\rangle\big|\le\eta\quad\text{in }Q_1,\qquad\text{for some }
 0<\eta\le\eta_2 .
\]
Then $|Dv(0,0)-q_0|\le C_5\,\eta$, and for every $r\in(0,1]$
\[
 \big|v(x,t)-v(0,0)-\langle Dv(0,0),x\rangle\big|\le C_5\,\eta\,r^{3/2}
 \qquad\text{for }(x,t)\in Q_r .
\]
\end{lemma}

\begin{proof}
Let $\eta_1$, $\rho_0$ and $C_4$ be as in Lemma \ref{lem:improve}, and let
\[
 \eta_2=\min\Big\{\eta_1,\ \frac{1-\rho_0^{1/2}}{4\,C_4}\Big\}.
\]
We construct by induction linear functions $P_k(x)=a_k+\langle q_k,x\rangle$, $k\ge0$,
such that
\begin{equation}\label{induction}
 |v-P_k|\le\eta\,\rho_0^{3k/2}\ \ \text{in }Q_{\rho_0^k},\qquad
 |a_{k+1}-a_k|\le C_4\,\eta\,\rho_0^{3k/2},\qquad|q_{k+1}-q_k|\le C_4\,\eta\,\rho_0^{k/2}.
\end{equation}
We start with $a_0=0$ and the given $q_0$. Suppose that $P_0,\dots,P_k$ have been
constructed. By \eqref{induction},
\[
 |q_k-q_0|\le C_4\,\eta\sum_{i\ge0}\rho_0^{i/2}=\frac{C_4\,\eta}{1-\rho_0^{1/2}}\le\frac14,
\]
and therefore $1/2\le|q_k|\le2$. We consider the rescaled function
\[
 v_k(x,t)=\frac{v(\rho_0^kx,\rho_0^{2k}t)}{\rho_0^k},\qquad(x,t)\in Q_1 .
\]
Since $Dv_k(x,t)=Dv(\rho_0^kx,\rho_0^{2k}t)$, $D^2v_k=\rho_0^k\,D^2v$ and $\p_tv_k=\rho_0^k\,\p_tv$, the
function $v_k$ is a smooth solution of the same equation \eqref{eq:eps}. Moreover, with
$\widetilde P_k(x)=\rho_0^{-k}a_k+\langle q_k,x\rangle$, the first inequality in \eqref{induction}
gives
\[
 |v_k-\widetilde P_k|\le\eta\,\rho_0^{k/2}\le\eta_1\qquad\text{in }Q_1 .
\]
By Lemma \ref{lem:improve} there is a linear function $\tilde a+\langle q_{k+1},x\rangle$ with
\[
 |\tilde a-\rho_0^{-k}a_k|+|q_{k+1}-q_k|\le C_4\,\eta\,\rho_0^{k/2},\qquad
 |v_k-\tilde a-\langle q_{k+1},x\rangle|\le\eta\,\rho_0^{k/2}\rho_0^{3/2}\ \ \text{in }Q_{\rho_0} .
\]
We let $a_{k+1}=\rho_0^k\,\tilde a$. Scaling back, we obtain \eqref{induction} with $k+1$ in
place of $k$.

By \eqref{induction} the sequences $a_k$ and $q_k$ converge to limits $a_\infty$ and
$q_\infty$, with
\[
 |a_k-a_\infty|\le\frac{C_4\,\eta\,\rho_0^{3k/2}}{1-\rho_0^{3/2}},\qquad
 |q_k-q_\infty|\le\frac{C_4\,\eta\,\rho_0^{k/2}}{1-\rho_0^{1/2}} .
\]
Taking $x=0$ and $t=0$ in the first inequality in \eqref{induction} we see that
$a_\infty=v(0,0)$. Let $r\in(0,1]$, let $k\ge0$ be such that $\rho_0^{k+1}<r\le\rho_0^k$, and let
$(x,t)\in Q_r$. Then
\[
 \big|v(x,t)-a_\infty-\langle q_\infty,x\rangle\big|
 \le|v-P_k|+|a_k-a_\infty|+|q_k-q_\infty|\,\rho_0^k
 \le C\,\eta\,\rho_0^{3k/2}\le C\,\rho_0^{-3/2}\,\eta\,r^{3/2}.
\]
Taking $t=0$ we see that $q_\infty=Dv(0,0)$. Finally, $|q_\infty-q_0|\le C_4\eta/(1-\rho_0^{1/2})$.
The lemma is proved.

\end{proof}

\section{Proof of the main results}\label{sec:proof}

In this section we complete the proofs of Theorems \ref{thm:finsler} and \ref{thm:general}.
We first combine the two alternatives of Section \ref{sec:alt} with the results of Section
\ref{sec:flat}, and we obtain a pointwise estimate for the solutions of the regularized
equations. We then show that a pointwise estimate of this kind implies the H\"older
continuity of the gradient. Finally we pass to the limit in the regularization.

\subsection{The estimate for the regularized equations}

The next proposition is the heart of the proof. It gives a $C^{1,\alpha}$ estimate at the
origin for the solutions of the regularized equations, with an error which vanishes as
$\eps\to0$.

\begin{proposition}\label{prop:main}
Let $A$ satisfy \eqref{A1}, \eqref{A2} and \eqref{A3}, and be of class $C^\infty$ in
$\Rn\setminus\{0\}$. There exist $\alpha\in(0,1/2]$ and $C_6>0$, depending only on $n$,
$\lambda$, $\Lambda$ and $L_A$, with the following property. Let $v$ satisfy \eqref{S}. Then
for every $r\in(0,1/2]$
\begin{equation}\label{propest}
 \big|v(x,t)-v(0,0)-\langle Dv(0,0),x\rangle\big|\le C_6\,\big(r^{1+\alpha}+\eps\,r\big)
 \qquad\text{for }(x,t)\in Q_r .
\end{equation}
\end{proposition}

\begin{proof}
\emph{Step 1. Choice of the constants.} Let $\eta_2$ and $C_5$ be the constants in Lemma
\ref{lem:iterate}, and let $\eta=\eta_2/4$. Let $\sigma$ be the constant given by Lemma
\ref{lem:flat} for this value of $\eta$. We choose
\[
 \ell=1-\frac\sigma4,\qquad\qquad\mu=\frac\sigma8,
\]
so that $2(1-\ell)+4\mu\le\sigma$. We may assume that $\sigma<1$, so that $\ell,\mu\in(0,1)$. Let
$\tau$ and $\delta$ be the constants given by Lemma \ref{lem:decay} for these values of $\ell$
and $\mu$. Decreasing $\delta$ if necessary, we may assume that $1-\delta\ge\tau^{1/2}$, and we
define $\alpha\in(0,1/2]$ by
\begin{equation}\label{alpha}
 1-\delta=\tau^{\alpha}.
\end{equation}
All these constants depend only on $n$, $\lambda$, $\Lambda$ and $L_A$. Finally, let $C_T$
be the constant in Lemma \ref{lem:time}.

\emph{Step 2. Rescaled functions.} For $j\ge0$ we let
\[
 \eps_j=\frac{\eps}{(1-\delta)^j},\qquad\qquad
 v_j(x,t)=\frac{v(\tau^jx,\tau^{2j}t)}{\tau^j\,(1-\delta)^j},\qquad(x,t)\in Q_1 .
\]
We have
\[
 Dv_j(x,t)=\frac{Dv(\tau^jx,\tau^{2j}t)}{(1-\delta)^j},\qquad
 D^2v_j=\frac{\tau^j\,D^2v}{(1-\delta)^j},\qquad\p_tv_j=\frac{\tau^j\,\p_tv}{(1-\delta)^j},
\]
and therefore, by Lemma \ref{lem:Aeps}(iii),
\[
 \p_tv_j=\Tr\Big(A_\eps\big((1-\delta)^jDv_j\big)\,D^2v_j\Big)
 =\Tr\big(A_{\eps_j}(Dv_j)\,D^2v_j\big).
\]
Thus $v_j$ solves the regularized equation with $\eps_j$ in place of $\eps$. For $j\ge0$ we
consider the statement
\[
 \mathcal P(j):\qquad|Dv|\le(1-\delta)^j\quad\text{in }Q_{\tau^j}.
\]
The statement $\mathcal P(j)$ is equivalent to $|Dv_j|\le1$ in $Q_1$. In particular
$\mathcal P(0)$ holds by \eqref{S}.

\emph{Step 3. The iteration.} Suppose that $\mathcal P(j)$ holds, that $\eps_j\le \ell/8$, and
that \eqref{alt1} holds for $v_j$ and for every unit vector $e$. Then $v_j$ satisfies the
assumptions of Lemma \ref{lem:decay}, and we obtain $|Dv_j|\le1-\delta$ in $Q_\tau$. This is
the statement $\mathcal P(j+1)$.

Since $\eps>0$, we have $\eps_j\to\infty$. Hence there is a first integer $k\ge0$ such that
one of the following two cases occurs:
\begin{itemize}
\item[(a)] $\eps_k>\ell/8$;
\item[(b)] $\eps_k\le \ell/8$, and there is a unit vector $e$ such that
\begin{equation}\label{alt2}
 \big|\{(x,t)\in Q_1\mid \langle Dv_k(x,t),e\rangle\le \ell\}\big|<\mu\,|Q_1| .
\end{equation}
\end{itemize}
By the first part of this step, $\mathcal P(j)$ holds for every $j=0,1,\dots,k$. We let
$q=Dv(0,0)$. By $\mathcal P(k)$ we have $|q|\le(1-\delta)^k$.

\emph{Step 4. The estimate for $r\in(\tau^{k+1}/2,1/2]$.} Let $0\le j\le k$ and
$r\in(\tau^{j+1}/2,\tau^j/2]$. The function $v_j$ satisfies $|Dv_j|\le1$ in $Q_1$, and by
\eqref{pucciv} it satisfies the assumptions of Lemma \ref{lem:time} with $L=1$. Hence
$|v_j(0,t')-v_j(0,0)|\le C_T|t'|^{1/2}$ for $t'\in[-1/4,0]$. Scaling back, we obtain
\[
 |v(0,t)-v(0,0)|\le C_T\,(1-\delta)^j\,|t|^{1/2}\qquad\text{for }-\frac{\tau^{2j}}{4}\le t\le0 .
\]
Let $(x,t)\in Q_r$. Since $Q_r\subset Q_{\tau^j}$, the statement $\mathcal P(j)$ gives
$|v(x,t)-v(0,t)|\le(1-\delta)^j\,r$. Since moreover $|q|\le(1-\delta)^k\le(1-\delta)^j$, we
obtain
\[
 \big|v(x,t)-v(0,0)-\langle q,x\rangle\big|\le(2+C_T)\,(1-\delta)^j\,r .
\]
By \eqref{alpha} and the choice of $r$,
\[
 (1-\delta)^j=\tau^{j\alpha}=\tau^{-\alpha}\,\big(\tau^{j+1}\big)^{\alpha}
 \le\Big(\frac{2}{\tau}\Big)^{\alpha}\,r^{\alpha}.
\]
Therefore
\begin{equation}\label{est1}
 \big|v(x,t)-v(0,0)-\langle q,x\rangle\big|\le(2+C_T)\Big(\frac2\tau\Big)^{\alpha}\,r^{1+\alpha}
 \qquad\text{for }(x,t)\in Q_r,\quad\frac{\tau^{k+1}}{2}<r\le\frac12 .
\end{equation}

\emph{Step 5. The estimate for small $r$ in the case (a).} In this case
$(1-\delta)^k<8\eps/\ell$. Let $r\le\tau^k/2$ and $(x,t)\in Q_r$. Arguing as in Step 4 with
$j=k$, we find
\[
 \big|v(x,t)-v(0,0)-\langle q,x\rangle\big|\le(2+C_T)\,(1-\delta)^k\,r
 \le\frac{8\,(2+C_T)}{\ell}\,\eps\,r .
\]
Together with \eqref{est1}, this proves \eqref{propest} in the case (a).

\emph{Step 6. The estimate for small $r$ in the case (b).} Let $e$ be the unit vector in
\eqref{alt2}. At the points where $\langle Dv_k,e\rangle>\ell$ we have, since $|Dv_k|\le1$,
\[
 |Dv_k-e|^2=|Dv_k|^2-2\,\langle Dv_k,e\rangle+1\le2\,(1-\ell),
\]
while at all points $|Dv_k-e|^2\le4$. By \eqref{alt2},
\[
 \int_{Q_1}|Dv_k-e|^2\,dx\,dt\le\big(2\,(1-\ell)+4\mu\big)\,|Q_1|\le\sigma\,|Q_1| .
\]
Since $\eps_k\le \ell/8\le1/8$, Lemma \ref{lem:flat} gives
\[
 \big|v_k(x,t)-v_k(0,0)-\langle e,x\rangle\big|\le\eta\qquad\text{in }Q_{1/4}.
\]
We now let
\[
 w(x,t)=4\,\Big(v_k\Big(\frac x4,\frac t{16}\Big)-v_k(0,0)\Big),\qquad(x,t)\in Q_1 .
\]
As in the proof of Lemma \ref{lem:iterate}, the function $w$ solves the regularized equation
with $\eps_k$. Moreover $|w-\langle e,x\rangle|\le4\eta=\eta_2$ in $Q_1$. By Lemma
\ref{lem:iterate},
\[
 \big|w(y,s)-\langle Dw(0,0),y\rangle\big|\le C_5\,\eta_2\,\varrho^{3/2}
 \qquad\text{for }(y,s)\in Q_\varrho,\ \ 0<\varrho\le1 .
\]
We have $Dw(0,0)=Dv_k(0,0)=q/(1-\delta)^k$, and for $(x,t)\in Q_r$ with $r\le\tau^k/4$ the
point $(4x/\tau^k,16t/\tau^{2k})$ belongs to $Q_{4r/\tau^k}$. Since
\[
 v(x,t)-v(0,0)-\langle q,x\rangle=\frac{\tau^k(1-\delta)^k}{4}\,
 \Big[w\Big(\frac{4x}{\tau^k},\frac{16t}{\tau^{2k}}\Big)
 -\Big\langle Dw(0,0),\frac{4x}{\tau^k}\Big\rangle\Big],
\]
we obtain, for $(x,t)\in Q_r$,
\[
 \big|v(x,t)-v(0,0)-\langle q,x\rangle\big|
 \le\frac{\tau^k(1-\delta)^k}{4}\ C_5\,\eta_2\,\Big(\frac{4r}{\tau^k}\Big)^{3/2}
 =2\,C_5\,\eta_2\,(1-\delta)^k\,\tau^{-k/2}\,r^{3/2}.
\]
By \eqref{alpha} we have $(1-\delta)^k\,\tau^{-k/2}=\tau^{-k(1/2-\alpha)}$, and since
$\alpha\le1/2$ and $r\le\tau^k$,
\[
 (1-\delta)^k\,\tau^{-k/2}\,r^{3/2}=r^{1+\alpha}\,\Big(\frac{r}{\tau^k}\Big)^{\frac12-\alpha}
 \le r^{1+\alpha}.
\]
Thus
\[
 \big|v(x,t)-v(0,0)-\langle q,x\rangle\big|\le2\,C_5\,\eta_2\,r^{1+\alpha}
 \qquad\text{for }(x,t)\in Q_r,\quad0<r\le\frac{\tau^k}{4}.
\]
Since $\tau^{k+1}/2<\tau^k/4$, together with \eqref{est1} this proves \eqref{propest} in the
case (b).

\end{proof}

\subsection{From pointwise expansions to H\"older continuity}

Proposition \ref{prop:main} provides, at a given point, a linear function which approximates
the solution to the order $1+\alpha$. The next lemma shows that, if such an approximation is
available at every point, with a uniform constant, then the function is differentiable with
respect to $x$, and its gradient is H\"older continuous in space and time. The argument is the
classical one of Campanato.

\begin{lemma}\label{lem:campanato}
Let $u\in C(Q_1)$, $\alpha\in(0,1)$ and $M\ge0$. Suppose that for every
$(x_0,t_0)\in Q_{1/2}$ there is a vector $q(x_0,t_0)$ such that
\begin{equation}\label{pointwise}
 \big|u(y,s)-u(x_0,t_0)-\langle q(x_0,t_0),y-x_0\rangle\big|\le M\,\varrho^{1+\alpha}
 \qquad\text{for }(y,s)\in Q_\varrho(x_0,t_0),\quad0<\varrho\le\frac18 .
\end{equation}
Then $u(\cdot,t_0)$ is differentiable at $x_0$, with $Du(x_0,t_0)=q(x_0,t_0)$, and for every
$(x_0,t_0),(x_1,t_1)\in Q_{1/2}$ with
$d=|x_1-x_0|+|t_1-t_0|^{1/2}\le1/16$ one has
\[
 |q(x_1,t_1)-q(x_0,t_0)|\le5\,M\,d^{\alpha}.
\]
Moreover $|u(x_0,t)-u(x_0,s)|\le M\,|t-s|^{(1+\alpha)/2}$ whenever $(x_0,t),(x_0,s)\in Q_{1/2}$
and $|t-s|\le1/64$.
\end{lemma}

\begin{proof}
Taking $s=t_0$ in \eqref{pointwise} we see that $u(\cdot,t_0)$ is differentiable at $x_0$,
with gradient $q(x_0,t_0)$. Let now $(x_0,t_0),(x_1,t_1)\in Q_{1/2}$ with $d\le1/16$. We may
assume that $t_1\le t_0$ and $d>0$. Let $y\in B_d(x_1)$. Then $|y-x_0|<2d$ and
$t_0-t_1\le d^2$, so that $(y,t_1)\in Q_{2d}(x_0,t_0)$. Clearly also $(y,t_1)\in Q_d(x_1,t_1)$.
Applying \eqref{pointwise} at the two points and subtracting, we find
\[
 \big|u(x_1,t_1)-u(x_0,t_0)-\langle q_0,y-x_0\rangle+\langle q_1,y-x_1\rangle\big|
 \le M\,(2d)^{1+\alpha}+M\,d^{1+\alpha}\le5\,M\,d^{1+\alpha},
\]
where $q_i=q(x_i,t_i)$. The expression inside the absolute value is an affine function of $y$
whose linear part is $\langle q_1-q_0,y\rangle$. Evaluating it at the two points
$y=x_1\pm\theta\,(q_1-q_0)/|q_1-q_0|$, with $0<\theta<d$, and subtracting, we obtain
$2\theta\,|q_0-q_1|\le10\,M\,d^{1+\alpha}$. Letting $\theta\to d$ we conclude that
$|q_0-q_1|\le5Md^\alpha$.

Finally, let $s<t$ with $t-s<1/64$, and let $\varrho\in\big((t-s)^{1/2},1/8\big]$. Then
$(x_0,s)\in Q_\varrho(x_0,t)$, and \eqref{pointwise} gives
$|u(x_0,s)-u(x_0,t)|\le M\varrho^{1+\alpha}$. Letting $\varrho\to(t-s)^{1/2}$ we obtain the
last assertion when $t-s<1/64$, and the case $t-s=1/64$ follows by continuity.

\end{proof}

\subsection{Proof of Theorem \ref{thm:general}}

Let $u\in C(\overline{Q_1})$ be a viscosity solution of \eqref{eq:A} in $Q_1$. Since $A$ is
homogeneous of degree zero, the function $u/\|u\|_{L^\infty(Q_1)}$ is also a viscosity
solution, and therefore we may assume that $\|u\|_{L^\infty(Q_1)}=1$.

\emph{Step 1. The case of a smooth matrix $A$.} We first assume that $A$ is of class
$C^\infty$ in $\Rn\setminus\{0\}$. For $0<\eps\le1$ let $u^\eps$ be the solution of
\eqref{dirichlet} with $g=u$ on $\p_pQ_1$. By Lemma \ref{lem:dirichlet} we have $|u^\eps|\le1$,
and by Lemma \ref{lem:conv} the functions $u^\eps$ converge to $u$ uniformly in
$\overline{Q_1}$. By Lemma \ref{lem:lip},
\[
 |Du^\eps|\le L_0\qquad\text{in }Q_{3/4}.
\]

Let $(x_0,t_0)\in Q_{1/2}$. The cylinder $Q_{1/4}(x_0,t_0)$ is contained in $Q_{3/4}$, and
its closure is contained in the set where $u^\eps$ is smooth. We let
\[
 v(x,t)=\frac{4}{L_0}\,u^\eps\Big(x_0+\frac x4,\,t_0+\frac t{16}\Big),\qquad(x,t)\in Q_1 .
\]
Then $Dv=Du^\eps/L_0$, so that $|Dv|\le1$ in $Q_1$. Moreover
\[
 D^2v=\frac{D^2u^\eps}{4L_0},\qquad\p_tv=\frac{\p_tu^\eps}{4L_0},
\]
and by Lemma \ref{lem:Aeps}(iii)
\[
 \p_tv=\Tr\big(A_\eps(L_0\,Dv)\,D^2v\big)=\Tr\big(A_{\eps/L_0}(Dv)\,D^2v\big).
\]
Since $L_0\ge1$, the function $v$ satisfies \eqref{S} with $\eps/L_0$ in place of $\eps$.
Proposition \ref{prop:main} gives, for $r\le1/2$,
\[
 \big|v(x,t)-v(0,0)-\langle Dv(0,0),x\rangle\big|
 \le C_6\,\Big(r^{1+\alpha}+\frac{\eps}{L_0}\,r\Big)\qquad\text{for }(x,t)\in Q_r .
\]
Let $0<\varrho\le1/8$ and $(y,s)\in Q_\varrho(x_0,t_0)$. The point
$(x,t)=(4(y-x_0),16(s-t_0))$ belongs to $Q_{4\varrho}$, and
\[
 u^\eps(y,s)-u^\eps(x_0,t_0)-\langle Du^\eps(x_0,t_0),y-x_0\rangle
 =\frac{L_0}{4}\,\big[v(x,t)-v(0,0)-\langle Dv(0,0),x\rangle\big].
\]
We conclude that
\begin{equation}\label{epsexp}
 \big|u^\eps(y,s)-u^\eps(x_0,t_0)-\langle Du^\eps(x_0,t_0),y-x_0\rangle\big|
 \le C_7\,\big(\varrho^{1+\alpha}+\eps\,\varrho\big),
\end{equation}
with $C_7=4^{1+\alpha}L_0C_6/4+C_6$.

Since $|Du^\eps(x_0,t_0)|\le L_0$, there is a sequence $\eps_j\to0$ such that
$Du^{\eps_j}(x_0,t_0)$ converges to a vector $q(x_0,t_0)$ with $|q(x_0,t_0)|\le L_0$. Letting
$j\to\infty$ in \eqref{epsexp} we obtain \eqref{pointwise} with $M=C_7$. By Lemma
\ref{lem:campanato}, $u$ is differentiable with respect to $x$ at every point of $Q_{1/2}$,
with $|Du|\le L_0$, and
\[
 |Du(x_1,t_1)-Du(x_0,t_0)|\le5\,C_7\,d^{\alpha}\qquad\text{if }d\le\frac1{16},
\]
where $d=|x_1-x_0|+|t_1-t_0|^{1/2}$. If $d>1/16$, then
\[
 |Du(x_1,t_1)-Du(x_0,t_0)|\le2L_0\le2L_0\,16^{\alpha}\,d^{\alpha}.
\]
This proves \eqref{mainest}. The estimate \eqref{timeest} follows from the last assertion of
Lemma \ref{lem:campanato} when $|t-s|\le1/64$, and from the inequality
$|u(x,t)-u(x,s)|\le2\le2\cdot64\,|t-s|^{(1+\alpha)/2}$ when $|t-s|>1/64$. The constants depend
only on $n$, $\lambda$, $\Lambda$ and $L_A$.

\emph{Step 2. The general case.} Let now $A$ satisfy \eqref{A1}, \eqref{A2} and \eqref{A3}.
We regularize $A$ by averaging over rotations. Let $SO(n)$ be the group of rotations of $\Rn$,
with its normalized Haar measure $dR$, and let $\vartheta_k\ge0$ be smooth functions on $SO(n)$
such that $\int_{SO(n)}\vartheta_k\,dR=1$ and $\vartheta_k(R)=0$ when $|R-I|>1/k$. We let
\[
 A_k(\xi)=\int_{SO(n)}A(R\,\xi)\,\vartheta_k(R)\,dR,\qquad\xi\ne0 .
\]
Each $A_k$ satisfies \eqref{A1} and \eqref{A2}, since $A_k(\xi)$ is an average of matrices
$A(R\xi)$. It satisfies \eqref{A3} with the same constant $L_A$, since $|R\xi-R\eta|=
|\xi-\eta|$. It is of class $C^\infty$ on the unit sphere: indeed, writing $\xi=S\,\bar e$ with
$S\in SO(n)$ and using the invariance of the Haar measure,
\[
 A_k(S\,\bar e)=\int_{SO(n)}A(R'\,\bar e)\,\vartheta_k(R'S^{-1})\,dR',
\]
which is a smooth function of $S$, and the map $S\mapsto S\bar e$ has smooth local sections.
By \eqref{A1}, $A_k$ is of class $C^\infty$ in $\Rn\setminus\{0\}$. Finally, for $|\xi|=1$,
\[
 |A_k(\xi)-A(\xi)|\le\int_{SO(n)}|A(R\xi)-A(\xi)|\,\vartheta_k(R)\,dR\le\frac{L_A}{k}\,,
\]
so that $A_k\to A$ uniformly on the unit sphere.

For each $k$, Lemma \ref{lem:conv} applied to $A_k$ provides a viscosity solution
$u_k\in C(\overline{Q_1})$ of $\p_tu_k=\Tr(A_k(Du_k)D^2u_k)$ in $Q_1$ with $u_k=u$ on
$\p_pQ_1$. By Lemma \ref{lem:dirichlet} the approximating solutions of Lemma \ref{lem:conv}
are bounded by one, and this is the only property of $u$ which was used in Step 1. By Step
1, each $u_k$ satisfies \eqref{pointwise} at every point of $Q_{1/2}$, with
the constant $M=C_7$ and the exponent $\alpha$, which depend only on $n$, $\lambda$, $\Lambda$
and $L_A$, and with vectors $q_k(x_0,t_0)$ such that $|q_k(x_0,t_0)|\le L_0$. Every $u_k$
satisfies the inequalities $\Mm(D^2u_k)\le\p_tu_k\le\Mp(D^2u_k)$ in the viscosity sense,
because by \eqref{pucci} the envelopes in Definition \ref{def:visc} are bounded by the Pucci
operators. By the remark preceding Lemma \ref{lem:conv}, the functions $u_k$ are
equicontinuous on $\overline{Q_1}$. A subsequence converges uniformly to a function
$\bar u\in C(\overline{Q_1})$ with $\bar u=u$ on $\p_pQ_1$. The argument in the proof of Lemma
\ref{lem:conv}, with $A_k$ in place of $A_{\eps_j}$, shows that $\bar u$ is a viscosity
solution of \eqref{eq:A}. Indeed, at a test function with $D\psi\ne0$ we use the uniform
convergence of $A_k$ to $A$ away from the origin, and at a test function with $D\psi=0$ we use
the fact that $A_k(e)$ belongs to the closed convex hull of $\{A(e')\mid |e'|=1\}$. By Lemma
\ref{lem:unique}, $\bar u=u$. Passing to the limit in \eqref{pointwise} for $u_k$, along a
further subsequence such that $q_k(x_0,t_0)$ converges, we see that $u$ satisfies
\eqref{pointwise} with the same constants. Lemma \ref{lem:campanato} then gives the
conclusion, exactly as in Step 1. This completes the proof of Theorem \ref{thm:general}.

\qed

\subsection{Proof of Theorem \ref{thm:finsler}}

By Lemma \ref{lem:APhi}, the matrix $A_\Phi$ satisfies \eqref{A1}, \eqref{A2} and \eqref{A3},
with constants which depend only on $p$, $\lambda_0$ and the $C^{2,1}$ norm of $\Phi$ on the
unit sphere. The equation \eqref{eq:flow} is the equation \eqref{eq:A} with $A=A_\Phi$, and
Theorem \ref{thm:finsler} follows from Theorem \ref{thm:general}.

\qed

\section*{Declaration of AI assistance}

During the preparation of this manuscript the author has been valuably assisted by Claude (Anthropic) in literature searching, in writing and editing the text under the author's direction, in checking the proofs, and in LaTeX formatting. All mathematical ideas, results, and arguments are those of the author, who assumes full responsibility for the entire content of the paper.


\begin{thebibliography}{99}

\bibitem{ACJS}
S.~N.~Armstrong, M.~G.~Crandall, V.~Julin and C.~K.~Smart,
\emph{Convexity criteria and uniqueness of absolutely minimizing functions},
Arch. Ration. Mech. Anal. \textbf{200} (2011), 405--443.

\bibitem{APR}
A.~Attouchi, M.~Parviainen and E.~Ruosteenoja,
\emph{$C^{1,\alpha}$ regularity for the normalized $p$-Poisson problem},
J. Math. Pures Appl. (9) \textbf{108} (2017), 553--591.

\bibitem{BG}
A.~Banerjee and N.~Garofalo,
\emph{Gradient bounds and monotonicity of the energy for some nonlinear
singular diffusion equations},
Indiana Univ. Math. J. \textbf{62} (2013), 699--736.

\bibitem{BP}
G.~Bellettini and M.~Paolini,
\emph{Anisotropic motion by mean curvature in the context of Finsler geometry},
Hokkaido Math. J. \textbf{25} (1996), 537--566.

\bibitem{BFK}
M.~Belloni, V.~Ferone and B.~Kawohl,
\emph{Isoperimetric inequalities, Wulff shape and related questions for strongly nonlinear
elliptic operators},
Z. Angew. Math. Phys. \textbf{54} (2003), 771--783.

\bibitem{CS}
F.~Chiarenza and R.~Serapioni,
\emph{A remark on a Harnack inequality for degenerate parabolic equations},
Rend. Sem. Mat. Univ. Padova \textbf{73} (1985), 179--190.

\bibitem{CSa}
A.~Cianchi and P.~Salani,
\emph{Overdetermined anisotropic elliptic problems},
Math. Ann. \textbf{345} (2009), 859--881.

\bibitem{CIL}
M.~G.~Crandall, H.~Ishii and P.-L.~Lions,
\emph{User's guide to viscosity solutions of second order partial differential equations},
Bull. Amer. Math. Soc. (N.S.) \textbf{27} (1992), 1--67.

\bibitem{Do}
K.~Does,
\emph{An evolution equation involving the normalized $p$-Laplacian},
Commun. Pure Appl. Anal. \textbf{10} (2011), 361--396.

\bibitem{FK}
V.~Ferone and B.~Kawohl,
\emph{Remarks on a Finsler-Laplacian},
Proc. Amer. Math. Soc. \textbf{137} (2009), 247--253.

\bibitem{FS}
E.~Ferretti and M.~V.~Safonov,
\emph{Growth theorems and Harnack inequality for second order parabolic equations},
in: Harmonic Analysis and Boundary Value Problems (Fayetteville, AR, 2000),
Contemp. Math. \textbf{277}, Amer. Math. Soc., Providence, RI, 2001, 87--112.

\bibitem{Ga}
N.~Garofalo,
\emph{Calculations for a general maximum principle: 1993 notes on the normalized parabolic
$p$-Laplacian},
preprint, 2026, arXiv:2609.13209.

\bibitem{Gi}
Y.~Giga,
\emph{Surface Evolution Equations. A Level Set Approach},
Monographs in Mathematics \textbf{99}, Birkh\"auser, Basel, 2006.

\bibitem{GGIS}
Y.~Giga, S.~Goto, H.~Ishii and M.-H.~Sato,
\emph{Comparison principle and convexity preserving properties for singular degenerate
parabolic equations on unbounded domains},
Indiana Univ. Math. J. \textbf{40} (1991), 443--470.

\bibitem{Gil}
B.~H.~Gilding,
\emph{H\"older continuity of solutions of parabolic equations},
J. London Math. Soc. (2) \textbf{13} (1976), 103--106.

\bibitem{IJS}
C.~Imbert, T.~Jin and L.~Silvestre,
\emph{H\"older gradient estimates for a class of singular or degenerate parabolic equations},
Adv. Nonlinear Anal. \textbf{8} (2019), 845--867.

\bibitem{IS}
C.~Imbert and L.~Silvestre,
\emph{An introduction to fully nonlinear parabolic equations},
in: An Introduction to the K\"ahler--Ricci Flow, Lecture Notes in Math. \textbf{2086},
Springer, Cham, 2013, 7--88.

\bibitem{JS}
T.~Jin and L.~Silvestre,
\emph{H\"older gradient estimates for parabolic homogeneous $p$-Laplacian equations},
J. Math. Pures Appl. (9) \textbf{108} (2017), 63--87.

\bibitem{LSU}
O.~A.~Lady\v zenskaja, V.~A.~Solonnikov and N.~N.~Ural'ceva,
\emph{Linear and Quasilinear Equations of Parabolic Type},
Translations of Mathematical Monographs \textbf{23}, American Mathematical Society,
Providence, RI, 1968.

\bibitem{LY}
S.-C.~Lee and H.~Yun,
\emph{$C^{1,\alpha}$-regularity for functions in solution classes and its application to
parabolic normalized $p$-Laplace equations},
J. Differential Equations \textbf{378} (2024), 539--558.

\bibitem{Li}
G.~M.~Lieberman,
\emph{Second Order Parabolic Differential Equations},
World Scientific, River Edge, NJ, 1996.

\bibitem{MPR}
J.~J.~Manfredi, M.~Parviainen and J.~D.~Rossi,
\emph{An asymptotic mean value characterization for a class of nonlinear parabolic equations
related to tug-of-war games},
SIAM J. Math. Anal. \textbf{42} (2010), 2058--2081.

\bibitem{Moo}
C.~Mooney,
\emph{Harnack inequality for degenerate and singular elliptic equations with unbounded drift},
J. Differential Equations \textbf{258} (2015), 1577--1591.

\bibitem{MY}
C.~Mooney and Y.~Yang,
\emph{The anisotropic Bernstein problem},
Invent. Math. \textbf{235} (2024), 211--232.

\bibitem{Mo}
P.~S.~Morfe,
\emph{Comparison principles for the Finsler infinity Laplacian with applications to minimal
Lipschitz extensions},
preprint, 2024, arXiv:2405.05684.

\bibitem{Ta}
J.~E.~Taylor,
\emph{Crystalline variational problems},
Bull. Amer. Math. Soc. \textbf{84} (1978), 568--588.

\bibitem{Wa1}
L.~Wang,
\emph{On the regularity theory of fully nonlinear parabolic equations. I},
Comm. Pure Appl. Math. \textbf{45} (1992), 27--76.

\bibitem{Wa2}
L.~Wang,
\emph{On the regularity theory of fully nonlinear parabolic equations. II},
Comm. Pure Appl. Math. \textbf{45} (1992), 141--178.

\end{thebibliography}
\end{document}